\documentclass[11pt,reqno,a4paper]{amsart}
\usepackage{amsmath,amssymb}
\usepackage[hmargin=24mm,vmargin=19mm]{geometry}
\usepackage[expansion=basictext]{microtype}
\usepackage[hidelinks,bookmarksnumbered]{hyperref}
\usepackage{needspace}
\newcommand{\D}{\mathbb D}
\newcommand{\C}{\mathbb C}
\newcommand{\T}{\mathbb T}
\renewcommand{\Re}{\operatorname{Re}}

\newtheorem{theorem}{Theorem}

\newtheorem{corollary}{Corollary}[section]
\newtheorem{lemma}{Lemma}[section]
\newtheorem{proposition}{Proposition}[section]
\numberwithin{equation}{section}
\allowdisplaybreaks[1]
\newcommand{\Mmap}{\mathcal M_\kappa}
\newcommand{\Jmap}{J_\kappa}
\newcommand{\qmeasure}{\mu_q}

\title[The inequalities of Helson, Kulikov and Bayart]{The inequalities of Helson, Kulikov and Bayart for homogeneous polynomials}

\author[D. M. Pellegrino]{Daniel M. Pellegrino}

\address{Departamento de Matem\'atica, Universidade Federal da Para\'iba,
Jo\~ao Pessoa, PB, Brazil}
\email{dmpellegrino@gmail.com}
\author[A. B. Raposo Jr.]{Anselmo B. Raposo Jr.}
\address{Coordena\c{c}\~ao do Curso de Matem\'atica -- Bacharelado,
Universidade Federal do Maranh\~ao, S\~ao Lu\'is, MA, Brazil}
\email{anselmo.junior@ufma.br}
\author[E. V. Teixeira]{Eduardo V. Teixeira}
\address{Department of Mathematics, Oklahoma State University,
Stillwater, OK 74078, USA}
\email{eduardo.teixeira@okstate.edu}
\date{}
\begin{document}
\begin{abstract}
We determine the order of the best constant in Kulikov's inequality
[Geom. Funct. Anal. \textbf{32} (2022), 938--949] for $m$-homogeneous
polynomials in arbitrarily many variables. It is $m^{-(2/p_0-1)/4}$,
up to absolute factors, for $m\ge1$ and $1\le p_0\le2$.
In particular, the best constant in Helson's inequality is of order
$m^{-1/4}$. For $1\le p\le2$ and even integers $q\ge2$, the best
constant in Bayart's inequality comparing the $L^q$ and $L^p$ norms
has the order conjectured by Defant and P\'erez. We determine this
constant exactly when $p$ is an even integer and $q$ is a positive
integer multiple of $p$.
\end{abstract}
\maketitle

\section{Introduction}

Let $\D$ denote the open unit disk in $\C$ and $\T$ its boundary.
For a polynomial $P$ on $\C^n$, put
\[
 \|P\|_r=\left(\int_{\T^n}|P(z)|^r\,d\sigma(z)\right)^{1/r}
 \qquad (0<r<\infty)
\]
where $\sigma$ is normalized Haar measure on $\T^n$.
Let $\mathbb N_0=\{0,1,\ldots\}$. For $\alpha\in\mathbb N_0^n$ put
$|\alpha|=\sum_j\alpha_j$ and $z^\alpha=\prod_j z_j^{\alpha_j}$.

In 2006, Helson \cite[(2.10) and (3.2)]{Helson} proved that every
polynomial $P(z)=\sum_\alpha c_\alpha z^\alpha$ satisfies
\[
 \left(\sum_\alpha\frac{|c_\alpha|^2}{\prod_{j=1}^n(\alpha_j+1)}\right)^{1/2}
 \le \|P\|_1.
\]
In one variable this is Carleman's inequality
\cite[Section~1]{BOSZ}. Kulikov \cite[Section~5]{Kul} obtained
the corresponding estimate for the full range $0<p_0<2$.
For $a\ge1$ and $k\in\mathbb N_0$ put
\[
 b_a(k)=\frac{\Gamma(k+a)}{\Gamma(a)\Gamma(k+1)}
       =\prod_{l=1}^k\left(1+\frac{a-1}{l}\right),\qquad
 d_a(\alpha)=\prod_{j=1}^n b_a(\alpha_j).
\]
Empty sums and products are understood to be zero and one, respectively.
For $0<p_0<2$, Kulikov's extension reads
\begin{equation}\label{coefficient}
 \left(\sum_\alpha\frac{|c_\alpha|^2}{d_{2/p_0}(\alpha)}\right)^{1/2}
 \le \|P\|_{p_0}.
\end{equation}
For $p_0=1$ this is Helson's inequality. At $p_0=2$ it becomes
Parseval's identity. In one variable the estimate was known for
positive integral $2/p_0$ by work of Burbea \cite{Burbea}.
Brevig, Ortega-Cerd\`a, Seip and Zhao \cite[Conjecture~1]{BOSZ}
conjectured the one-variable inequality for all $0<p_0\le2$.
Kulikov proved it and used Helson's iteration argument to pass to
several variables \cite[(5.1)--(5.2) and Theorem~5.1]{Kul}.

For homogeneous polynomials, the refinement of \eqref{coefficient}
in \cite[Theorem~C]{NAPT} involves the proportion of nonzero
exponents equal to one.

Constant polynomials give equality in \eqref{coefficient} for every
$p_0$. What is the best constant if all monomials have the same
degree $m\ge1$? Let $\mathcal P_m(\C^n)$ denote the space of
$m$-homogeneous polynomials in $n$ variables. For $0<p_0\le2$ put
\[
 K_m(p_0):=\sup_{\substack{n\ge1,\;P\in\mathcal P_m(\C^n)\\P\ne0}}
 \frac{\left(\displaystyle\sum_{|\alpha|=m}
 |c_\alpha|^2/d_{2/p_0}(\alpha)\right)^{1/2}}{\|P\|_{p_0}},
 \qquad P(z)=\sum_{|\alpha|=m}c_\alpha z^\alpha.
\]
We write $H_m=K_m(1)$.

Since $d_2(\alpha)=\prod_j(1+\alpha_j)\le 2^m$ for $|\alpha|=m$,
Helson's inequality and Parseval's identity give
$\|P\|_2\le 2^{m/2}\|P\|_1$ for $P\in\mathcal P_m(\C^n)$
(see \cite[(4.3)]{Helson}).
This estimate goes back to Bonami \cite[Theorem~III.7]{Bonami} (1970).
More generally, Beauzamy, Bombieri, Enflo and Montgomery
\cite[Lemma~1.C.1]{BBEM} compared the $L^p$ and $L^q$ norms of
homogeneous polynomials for $1\le p\le q<\infty$ when either $p=2$
or $q=2$.
Using Weissler's hypercontractivity theorem \cite[Corollary~2.1]{Weissler},
Bayart \cite[Theorem~9]{Bayart} proved in 2002 that
\[
 \|P\|_q\le(q/p)^{m/2}\|P\|_p
 \qquad (1\le p\le q<\infty)
\]
for every $P\in\mathcal P_m(\C^n)$ (see also \cite[Lemma~2]{DFOOS}).
We denote by $B_m(p,q)$ the best constant in Bayart's inequality
for $m$-homogeneous polynomials in arbitrary dimension
(see Defant and P\'erez \cite[Section~1]{DP}). Thus
\[
 B_m(p,q):=\sup_{\substack{n\ge1,\;P\in\mathcal P_m(\C^n)\\P\ne0}}
 \frac{\|P\|_q}{\|P\|_p}
 \qquad (0<p\le q<\infty).
\]
By homogenization \cite[proof of Theorem~2.1(i)]{DM}, $B_m(p,q)$ is
also the optimal constant for polynomials of total degree at most $m$.

For $0<p<q<\infty$, Defant and Masty\l o
\cite[Theorem~2.1]{DM} showed that $\sqrt{q/p}$ is the least $A$
for which $B_m(p,q)\le A^m$ for every $m\ge1$. Their proof of
optimality rests on a result of Kwapie\'n, published in
\cite[Proposition~2.1]{DM}. Even among homogeneous polynomials
that are affine in each variable, Kwapie\'n obtained the lower bound
\[
 B_m(p,q)\ge
 \frac{\Gamma(1+mq/2)^{1/q}}{\Gamma(1+mp/2)^{1/p}}.
\]
For fixed $p$ and $q$, Stirling's formula gives a factor of order
$m^{1/(2q)-1/(2p)}$ in addition to $(q/p)^{m/2}$.
Defant and P\'erez \cite[Section~5]{DP} conjectured that
\begin{equation}\label{defant-perez}
 B_m(p,q)\le \left(\frac{q}{p}\right)^{m/2}
 m^{\frac1{2q}-\frac1{2p}}
 \qquad(1\le p<q<\infty).
\end{equation}
Defant and P\'erez \cite[Section~5]{DP} stated that elementary
arguments give \eqref{defant-perez} when $p$ and $q$ are powers of
two and sketched the proof for $p=2$, $q=4$. Their convolution
estimate in this case, together with Kwapie\'n's lower bound, gives
the exact value of $B_m(2,4)$. Iteration and passage to powers of
the polynomial give the exact constant for even $p$ whenever $q/p$
is a power of two.

Kwapie\'n's construction also gives a lower bound for $K_m(p_0)$,
since all the monomials in his polynomials have the same weight
(see Proposition~\ref{prop:gaussian-lower}). We prove the matching
upper bound up to an absolute factor, uniformly for $1\le p_0\le2$.
For $1\le p\le2$ and even $q\ge2$ this leads to an upper bound
for $B_m(p,q)$ which agrees with Kwapie\'n's lower bound up to an
absolute factor. For even $p$ we extend the convolution argument
of Defant and P\'erez to every positive integer $q/p$. In this case
Kwapie\'n's lower bound equals $B_m(p,q)$ and
\eqref{defant-perez} holds for $p<q$.

Throughout, $c$ and $C$ denote positive absolute constants whose
values may change from one occurrence to the next. We write $A\asymp B$
if $cB\le A\le CB$.

\begin{theorem}\label{main}
Uniformly for integers $m\ge1$ and $1\le p_0\le2$,
\[
 K_m(p_0)\asymp m^{-\frac14(2/p_0-1)}.
\]
\end{theorem}

\begin{corollary}\label{helson}
For integers $m\ge1$,
\[
 H_m\asymp m^{-1/4}.
\]
\end{corollary}

\begin{corollary}\label{bayart}
Uniformly for integers $m\ge1$ and $1\le p_0\le2$,
\[
 B_m(p_0,2)\asymp (2/p_0)^{m/2}m^{-\frac14(2/p_0-1)}.
\]
In particular, $B_m(1,2)\asymp 2^{m/2}m^{-1/4}$.
\end{corollary}

\begin{corollary}\label{even-exponents}
\begin{enumerate}
\setlength{\itemsep}{2pt}
\setlength{\parsep}{0pt}
\item[(i)] Uniformly for integers $m,k\ge1$ and $1\le p_0\le2$,
\[
 B_m(p_0,2k)\asymp
 \frac{\Gamma(1+km)^{1/(2k)}}{\Gamma(1+mp_0/2)^{1/p_0}}
 \asymp\left(\frac{2k}{p_0}\right)^{m/2}
 m^{\frac1{4k}-\frac1{2p_0}}.
\]
\item[(ii)] For all integers $m,k,\ell\ge1$,
\[
 B_m(2\ell,2k\ell)
 =\frac{\Gamma(1+k\ell m)^{1/(2k\ell)}}
        {\Gamma(1+\ell m)^{1/(2\ell)}}
 =\left(\frac{(k\ell m)!}{((\ell m)!)^k}\right)^{1/(2k\ell)}.
\]
For $k\ge2$, the bound \eqref{defant-perez} holds.
\end{enumerate}
The same assertions hold for the optimal constants over polynomials of
total degree at most $m$ in arbitrary dimension.
\end{corollary}

\Needspace{13\baselineskip}
\section{Estimates for the coefficients}\label{sec:coeff}
Consider first the monomials for which the exponents exceeding
$\sqrt m$ contribute more than half the degree. For these monomials
the growth of the individual factors $b_{2/p_0}(\alpha_j)$ supplies
the required power of $m$.

\begin{lemma}\label{large}
Let $m,n\ge1$, $1\le p_0<2$, and let
$P(z)=\sum_{|\alpha|=m}c_\alpha z^\alpha\in\mathcal P_m(\C^n)$.
Put $a_*=2/p_0$, $\omega=a_*-1$ and
$\mathcal S=\{\alpha:|\alpha|=m,\ \sum_{j:\alpha_j\le\sqrt m}\alpha_j\ge m/2\}$.
Here $d_a(\alpha)=\prod_j b_a(\alpha_j)$.
Then
\[
 \sum_{\substack{|\alpha|=m\\\alpha\notin\mathcal S}}
 \frac{|c_\alpha|^2}{d_{a_*}(\alpha)}
 \le C m^{-\omega/2}\|P\|_{p_0}^2.
\]
\end{lemma}

\begin{proof}
Put $M(\alpha)=\sum_{j:\alpha_j\le\sqrt m}\alpha_j$.
By concavity of the logarithm,
\[
 b_{a_*}(k)=\prod_{\ell=1}^k(1+\omega/\ell)
 \ge\prod_{\ell=1}^k(1+1/\ell)^\omega=(1+k)^\omega .
\]
{For every $|\alpha|=m$ put
\[
 V_\alpha=m^{-1}\sum_j\alpha_j b_{a_*}(\alpha_j).
\]
If $|\alpha|=m$ and $\alpha\notin\mathcal S$, then}
\[
 V_\alpha
 \ge m^{\omega/2}\frac{m-M(\alpha)}m\ge\tfrac12 m^{\omega/2}.
\]
It suffices to prove
\[
 \sum_{|\alpha|=m}V_\alpha\frac{|c_\alpha|^2}{d_{a_*}(\alpha)}
 \le \frac{2}{p_0}\|P\|_{p_0}^2.
\]
Write $r=p_0$, $\partial_j=\partial/\partial z_j$ and let $dA$ be
normalized area measure on $\D$. Fix $z_j=w$ and write $z'$ and
$\alpha'$ for the vectors obtained by deleting the $j$th coordinate.
When $n=1$, we regard $\T^{n-1}$ as a one-point probability space.
Since $\alpha_j=m-|\alpha'|$, distinct monomials of $P$ have distinct
indices $\alpha'$. Applying \eqref{coefficient} to $\partial_jP(w,\cdot)$ in $z'$ gives
\[
 \sum_{\substack{|\alpha|=m\\\alpha_j>0}}
 \frac{\alpha_j^2|w|^{2\alpha_j-2}|c_\alpha|^2}{d_{a_*}(\alpha')}
 \le\|\partial_jP(w,\cdot)\|_r^2 .
\]
{Since $d_{a_*}(\alpha)=b_{a_*}(\alpha_j)d_{a_*}(\alpha')$ and
\[
 \int_\D k^2|w|^{2k-2}\,dA(w)=2k^2\int_0^1 t^{2k-1}\,dt=k
\]
for $k\ge1$, integration gives}
\[
 \sum_{|\alpha|=m}\alpha_j b_{a_*}(\alpha_j)
       \frac{|c_\alpha|^2}{d_{a_*}(\alpha)}
\le\int_\D\|\partial_jP(w,\cdot)\|_r^2\,dA(w).
\]

Let $h=|P|^2+\rho$, $\rho>0$, and $M=\int_{\T^n}h^{r/2}\,d\sigma$.
Let $\Delta_j$ be the real Laplacian in $z_j$. Since
$\Delta_j h=4|\partial_jP|^2$ and
$|\nabla_jh|^2=4|P|^2|\partial_jP|^2$, the chain rule gives
\begin{equation}\label{regular}
 \Delta_j h^{r/2}
 =2r h^{r/2-2}\big(\rho+\tfrac r2|P|^2\big)|\partial_jP|^2
 \ge r^2 h^{r/2-1}|\partial_jP|^2 .
\end{equation}

{Put
\[
 A(w)=\int_{\T^{n-1}}h(w,z')^{r/2}\,d\sigma(z')
\]
for $|w|\le1$. For $\lambda\in\T$, the identity
$P(\lambda w,\lambda z')=\lambda^mP(w,z')$ and rotation invariance give
$A(\lambda w)=A(w)$.} Thus $A=M$ on $\T$
and $A\le M$ on $\D$ by \eqref{regular} and the maximum principle.
For $r<2$, H\"older's inequality with exponents $2/r$ and $2/(2-r)$ gives
\[
 \begin{aligned}
 \|\partial_jP(w,\cdot)\|_r^2
 &=\left(\int_{\T^{n-1}}(h^{r/2-1}|\partial_jP|^2)^{r/2}
                   (h^{r/2})^{1-r/2}\,d\sigma\right)^{2/r}\\
 &\le A(w)^{2/r-1}\int_{\T^{n-1}}h^{r/2-1}|\partial_jP|^2\,d\sigma\\
 &\le\frac{M^{2/r-1}}{r^2}\int_{\T^{n-1}}\Delta_j h^{r/2}\,d\sigma(z').
 \end{aligned}
\]

On $|z_j|=1$ the outward normal derivative of $h^{r/2}$ is
$r h^{r/2-1}\Re(\bar P z_j\partial_jP)$. Since $dA$ is normalized,
{Green's formula \cite[(1.1)]{ABR} reads
\[
 \int_\D\Delta u\,dA=2\int_\T\partial_n u\,d\sigma.
\]}
Using $\sum_j z_j\partial_jP=mP$, we obtain
\[
 \begin{aligned}
 \sum_j\int_{\T^{n-1}}\int_\D \Delta_j h^{r/2}\,dA\,d\sigma(z')
 &=2r\int_{\T^n} h^{r/2-1}\Re\Big(\bar P\sum_j z_j\partial_jP\Big)\,d\sigma\\
 &=2rm\int_{\T^n} h^{r/2-1}|P|^2\,d\sigma\le2rmM .
 \end{aligned}
\]
Summing over $j$ and dividing by $m$ gives
\[
 \sum_{|\alpha|=m}V_\alpha\frac{|c_\alpha|^2}{d_{a_*}(\alpha)}
 \le\frac{M^{2/r-1}}{mr^2}\,2rmM=\frac2r M^{2/r}.
\]
{As $\rho\downarrow0$,
\[
 M=\int_{\T^n}(|P|^2+\rho)^{r/2}\,d\sigma\to\|P\|_r^r
\]
by uniform convergence on $\T^n$.}
\end{proof}

For the remaining monomials, even the largest exponent may be one.
We therefore consider the sum of the exponents in a random set of
coordinates. The exponents at most $\sqrt m$ account for at least
half the degree, and their squares sum to at most $m^{3/2}$.

\Needspace{13\baselineskip}
Let $1\le p_0<2$ and $0<c_0\le1/4$.
For $1<p\le a_*=2/p_0$ put
$\pi_p=c_0{(p-1)^2}$. Let $U$ be a random subset
of $E=\{1,\ldots,n\}$ obtained by including each index independently
with probability $\pi_p$. A similar random partition of the coordinates
is used in \cite[proof of Lemma~6.4]{NAPT} to estimate sums over
monomial supports. Here it is the total degree in the coordinates
of $U$ that enters the weight.
We denote the characteristic function of a
set $A$ by $\mathbf1_A$. Using natural logarithms, define $\ell_p\colon\mathbb N_0^n\to[0,\infty)$
and the weights $W_\alpha$ by
\begin{equation}\label{weights}
 \ell_p(\alpha)=\mathbb E\log\left(1+\sum_{j\in U}\alpha_j\right),
 \qquad W_\alpha=\exp\left(\int_1^{a_*}\ell_p(\alpha)\,\frac{dp}{p_0p^2}\right).
\end{equation}
For each $\alpha$, the function $p\mapsto\ell_p(\alpha)$ extends
continuously to $p=1$, with value zero.

\begin{lemma}\label{path}
There is an absolute $c_0\in(0,1/4]$ such that for $1\le p_0<2$
and every $m$-homogeneous polynomial
$P(z)=\sum_{|\alpha|=m}c_\alpha z^\alpha$ in $n$ variables, with
$a_*=2/p_0$ and the weights $W_\alpha$ given by \eqref{weights}, we have
\[
 \sum_{|\alpha|=m}W_\alpha\frac{|c_\alpha|^2}{d_{a_*}(\alpha)}
 \le C\|P\|_{p_0}^2 ,
\]
where $d_{a_*}(\alpha)=\prod_j b_{a_*}(\alpha_j)$ and
$b_{a_*}(k)=\Gamma(k+a_*)/(\Gamma(a_*)\,k!)$.
\end{lemma}

\begin{lemma}\label{small}
Let $m,n\ge1$, $1\le p_0<2$, and let
$P(z)=\sum_{|\alpha|=m}c_\alpha z^\alpha\in\mathcal P_m(\C^n)$.
Put $a_*=2/p_0$, $\omega=a_*-1$ and
$\mathcal S=\{\alpha:|\alpha|=m,\ \sum_{j:\alpha_j\le\sqrt m}\alpha_j\ge m/2\}$.
Here $d_a(\alpha)=\prod_j b_a(\alpha_j)$.
Then
\[
 \sum_{\substack{|\alpha|=m\\\alpha\in\mathcal S}}
 \frac{|c_\alpha|^2}{d_{a_*}(\alpha)}
 \le C m^{-\omega/2}\|P\|_{p_0}^2.
\]
\end{lemma}

\begin{proof}
Choose $c_0$ as in Lemma~\ref{path}, whose proof is given in
Section~\ref{sec:rotation}. It suffices to show that
$W_\alpha\ge c m^{\omega/2}$ whenever $\alpha\in\mathcal S$.

Fix such an $\alpha$ and $1<p\le a_*$. Write $\pi=\pi_p$ and
$\xi_j=\mathbf1_{\{j\in U\}}$.
{Put $M=\sum_{j:\alpha_j\le\sqrt m}\alpha_j\ge m/2$ and
\[
 Y=\sum_{\alpha_j\le\sqrt m}\xi_j\alpha_j.
\]}
Then $\mathbb EY=\pi M$ and
\[
 \operatorname{Var}(Y)=\pi(1-\pi)\sum_{\alpha_j\le\sqrt m}\alpha_j^2
 \le\pi M\sqrt m.
\]
By Chebyshev's inequality,
$\Pr(Y<\pi M/2)\le4\sqrt m/(\pi M)$. Hence
\[
 \mathbb E(1+Y)^{-1/2}
 \le \frac{4\sqrt m}{\pi M}+\sqrt{\frac2{\pi M}}
 \le\frac{10}{\pi\sqrt m}.
\]
{By Jensen's inequality,
\[
 \mathbb E\log(1+Y)\ge-2\log\mathbb E(1+Y)^{-1/2}.
\]}
Since $Y\le\sum_{j\in U}\alpha_j$, it follows that
\[
 \ell_p(\alpha)\ge\log m+2\log(\pi_p/10)
 \ge\log m-C\log(e/(p-1)).
\]
By \eqref{weights},
\[
 \log W_\alpha\ge
 \log m\int_1^{a_*}\frac{dp}{p_0p^2}
 -C\int_1^{a_*}\log\frac e{p-1}\,dp,
\]
since $p_0p^2\ge1$. As
\[
 \int_1^{a_*}\frac{dp}{p_0p^2}=\frac{1-1/a_*}{p_0}=\frac{\omega}{2},
 \qquad
 \int_1^{a_*}\log\frac e{p-1}\,dp=\omega\log\frac{e^2}{\omega},
\]
{we have
\[
 \log W_\alpha\ge(\omega/2)\log m-C\omega\log(e^2/\omega).
\]}

{Since $\omega\log(e^2/\omega)\le2$, we obtain}
\[
 \sum_{\alpha\in\mathcal S}\frac{|c_\alpha|^2}{d_{a_*}(\alpha)}
 \le C m^{-\omega/2}\sum_{|\alpha|=m}W_\alpha
       \frac{|c_\alpha|^2}{d_{a_*}(\alpha)}
 \le C' m^{-\omega/2}\|P\|_{p_0}^2 .
\]
\end{proof}

\section{Estimates on the disk}\label{sec:disk}

For $1<p\le2$ put $\varepsilon=p-1$.
Let $dA$ be normalized area measure on $\D$. Define
$V\colon\D\to(0,1]$ and measures $\tau,\nu_p$ on $\D$ by
\begin{equation}\label{bergman-measure}
 V(z)=(1-|z|^2)^p,\qquad d\tau(z)=\frac{dA(z)}{(1-|z|^2)^2},
 \qquad d\nu_p=\varepsilon V\,d\tau.
\end{equation}
Equivalently, $d\nu_p(z)=\varepsilon(1-|z|^2)^{p-2}\,dA(z)$.
Define $X\colon\D\to[0,\infty)$ by $X(z)=-\log(1-|z|^2)$ and write $X_j=X(z_j)$.
In polar coordinates the substitution $t=1-|z|^2$ gives the measure
$\varepsilon t^{\varepsilon-1}\,dt$ on $(0,1)$. Thus $\nu_p$ is a probability
measure and $\int X\,d\nu_p=1/\varepsilon$.
For a finite set $S$, let $\nu_p^S$ be the product measure on $\D^S$
and put $V_S(z)=\prod_{j\in S}V(z_j)$. For $S=\varnothing$, $\D^S$ is a singleton of mass one.

For a bounded measurable function $f\colon\D^S\to[0,\infty)$
with $\int_{\D^S} f\,d\nu_p^S=1$, define
\begin{equation}\label{deficit}
 D_p(f)=-\int f\log(fV_S)\,d\nu_p^S-\frac{p|S|}{\varepsilon},
 \qquad 0\log 0=0 .
\end{equation}

The normalization gives $D_p(1)=0$. For averages of powers of
moduli of analytic functions, this is the minimum of $D_p$.
The one-variable argument uses the distribution function method
of Nicola and Tilli \cite{NT} in the Euclidean setting and Kulikov
\cite{Kul} on the disk, in the general form given by Kulikov,
Nicola, Ortega-Cerd\`a and Tilli \cite{KNOT}.

\begin{lemma}\label{local}
Let $1<p\le\kappa\le2$ and let $S$ be a finite set.
The functional $D_p$ in \eqref{deficit}, on bounded probability densities
with respect to $\nu_p^S$, is concave.
Let $(Y,\eta)$ be a probability space.
Suppose $F\colon\D^S\times Y\to\C$ is measurable, $\sup|F|<\infty$
and $F(\cdot,y)$ is analytic for each $y\in Y$. Define
$g\colon\D^S\to[0,\infty)$ by
\begin{equation}\label{average}
 g(z)=\int_Y |F(z,y)|^\kappa\,d\eta(y).
\end{equation}
Assume $\int_{\D^S}g\,d\nu_p^S=1$. Then $D_p(g)\ge0$.
If $|S|=1$, identify $\D^S$ with $\D$. Then $gV\le1$ and, for
$0<t\le1$ and $G_t(x)=\tfrac12(x-t)_+^2$, where $x_+=\max\{x,0\}$,
\begin{equation}\label{eq:cut}
 D_p(g)=\varepsilon\int[V\log V-gV\log(gV)]\,d\tau
 \ge p\int[G_t(V)-G_t(gV)]\,d\tau .
\end{equation}
\end{lemma}

\begin{proof}
By \eqref{deficit},
\[
 D_p(f)=p\int f\sum_{j\in S}(X_j-1/\varepsilon)\,d\nu_p^S
             -\int f\log f\,d\nu_p^S .
\]
Jensen's inequality for $x\log x$ and Fubini's theorem give
concavity, including for averages of uniformly bounded functions
of integral one.

Suppose first that $|S|=1$ and set
\[
 g_\rho(z)=
 \frac{\int_Y(|F(z,y)|^2+\rho)^{\kappa/2}\,d\eta(y)}
 {\int_\D\int_Y(|F(u,y)|^2+\rho)^{\kappa/2}\,d\eta(y)\,d\nu_p(u)}
 \qquad(\rho>0).
\]
Since $\rho>0$, Cauchy's estimates \cite[Theorem~10.26]{Rudin},
uniform in $y$ on compact disks, justify differentiation under the
integral and give $\log g_\rho\in C^\infty(\D)$. By the same estimates
$z\mapsto (F(z,\cdot),\sqrt{\rho})$ is analytic with values in
$L^\kappa(Y,\eta;\C^2)$ (with the Euclidean norm on $\C^2$).
Since $g_\rho$ is proportional to the $\kappa$th power of its norm,
$\log g_\rho$ is subharmonic by \cite[Lemma~3.4.6]{Aup}.

Equip $\D$ with the hyperbolic metric having area measure
$d\tau=dA/(1-|z|^2)^2$. Its Laplacian is
$\Delta_{\D}=\pi(1-|z|^2)^2\Delta$. Put $u_\rho=\log(g_\rho V)$. Then
\[
 \Delta_{\D}u_\rho\ge-4\pi p,\qquad
 \varepsilon\int_\D e^{u_\rho}\,d\tau=1 .
\]
Since $g_\rho$ is bounded and $V$ vanishes on $\T$, the sets
$\{u_\rho\ge a\}$ are compact in $\D$ for every real $a$.
\begingroup
With $M=\max g_\rho V$ and $\mu(x)=\tau\{g_\rho V\ge x\}$,
\cite[Theorem~1.2 and Section~4.3]{KNOT}, with isoperimetric profile
$4\pi(s+s^2)$, gives that $x^{1/p}(1+\mu(x))$ is nonincreasing
on $(0,M)$.
{Consequently,
\[
 \mu(x)\ge(M/x)^{1/p}-1
\]
for $0<x<M$; integration and $\varepsilon\int_0^\infty\mu(x)\,dx=1$ imply $M\le1$.}

The distribution function of $V$ is $\mu_0(x)=x^{-1/p}-1$ on
$(0,1)$ and $\mu_0(x)=0$ for $x\ge1$.
In the variable $\log x$, it satisfies the equation
$\mu_0'=-(1+\mu_0)/p$ for $0<x<1$.
By \cite[Lemma~3.1]{KNOT}, the difference $\mu-\mu_0$ changes
sign at most once, from positive to negative; its integral is zero.
Put $A=\int(\mu-\mu_0)_+\,dx$.
If $A>0$, choose $b\in(0,1)$ at which $\mu-\mu_0$ changes sign.
Under the substitution $x=be^{-v}$, $v\ge0$, the measure
$(\mu-\mu_0)_+\,dx$ becomes $b^{\varepsilon/p}e^{-\varepsilon v/p}a(v)\,dv$,
where $a(v)=(x^{1/p}(1+\mu(x))-1)_+$ is nondecreasing.
Since $a(v+t)\ge a(v)$ for $v,t\ge0$, the integral of this measure
over $[t,\infty)$ is at least $e^{-\varepsilon t/p}A$. Integrating in $t$ and using the sign of the
difference on $(b,1)$ gives
\[
 D_p(g_\rho)=\varepsilon\int_0^1\log(b/x)(\mu-\mu_0)(x)\,dx
 \ge pA.
\]
The identity follows by integrating the distribution functions against
$1+\log x$ and using their equal integrals. If $A=0$, the deficit is zero.
Since $0\le G_t'\le1$ on $[0,1]$,
$\int[G_t(V)-G_t(g_\rho V)]\,d\tau\le A$.
Since $g_\rho\to g$ uniformly, for each fixed $p>1$ the function
$CV(1+X)$ is an integrable majorant for
$|g_\rho V\log(g_\rho V)|$ and $G_t(g_\rho V)$ as $\rho\downarrow0$.
Passing to the limit gives $gV\le1$, $D_p(g)\ge0$ and \eqref{eq:cut}.
\endgroup

For $|S|\ge2$ fix $j\in S$ and write $z=(x,z')$, with $x=z_j$.
Put $h(x)=\int g(x,z')\,d\nu_p^{S\setminus\{j\}}(z')$ and
$g_x(z')=g(x,z')/h(x)$ when $h(x)>0$. The chain rule for relative entropy
\cite[Section~2.5]{PW}, applied to $g\,d\nu_p^S$ relative to the
product measure $\nu_p^S$, gives
\begin{equation}\label{conditional}
 D_p(g)=D_p(h)+\int_{\{h>0\}}D_p(g_x)h(x)\,d\nu_p(x).
\end{equation}
Indeed, the linear term in $D_p$ is additive in the coordinates.
Both $h$ and $g_x$ have the form \eqref{average}: for $h$ integrate
also in $z'$, and for $g_x$ replace $F(x,\cdot,y)$ by
$h(x)^{-1/\kappa}F(x,\cdot,y)$.
Induction yields $D_p(g)\ge0$ for every nonempty finite $S$.

If $S=\varnothing$, the condition $\int g\,d\nu_p^S=1$ gives $g=1$ and $D_p(1)=0$.
\end{proof}

For a quantitative estimate, the comparison of distribution functions
is combined with a local estimate near a maximum. For this approach
to stability in the case of the generalized Wehrl entropy, see Frank,
Nicola and Tilli \cite{FNT}. For $\kappa=2$, Melentijevi\'c \cite[Theorems~1 and~3]{Mel} obtained
quantitative stability estimates for Kulikov's convex functionals on
weighted Bergman spaces. For related uniform concentration estimates,
see \cite{GKMR}. For averages of $\kappa$-powers, the distance to the
constant density can be estimated uniformly as $p\downarrow1$, provided
that $gV$ attains its maximum at the origin.

\begin{lemma}\label{centered}
Let $1<p\le\kappa\le2$. Let $(Y,\eta)$ be a probability space and
$F\colon\D\times Y\to\C$ a bounded measurable function such that
$F(\cdot,y)$ is analytic for each $y\in Y$.
Put $g(z)=\int_Y|F(z,y)|^\kappa\,d\eta(y)$ and assume
$\int_\D g\,d\nu_p=1$.
If $(1-|z|^2)^p g(z)\le g(0)$ for every $z\in\D$, then
\[
 1-g(0)+\left(\int_\D|g-1|\,d\nu_p\right)^2
 \le {C D_p(g)}.
\]
{Here $C$ is an absolute constant, independent of $p$ and $\kappa$.}
\end{lemma}

\begin{proof}
Put $M=g(0)$ and $\delta=1-M$. Since $gV\le M$ and $\int g\,d\nu_p=1$,
Lemma~\ref{local} gives $0<M\le1$. Write $a_y=F(0,y)$,
$b_y(z)=F(z,y)-a_y$, and set
\begin{equation}\label{remainder}
 H(z)=\kappa\Re\int |a_y|^{\kappa-2}\bar a_y b_y(z)\,d\eta(y),
 \qquad R=g-M-H,
\end{equation}
using zero for the integrand when $a_y=0$. Convexity gives $R\ge0$;
$H$ is harmonic, $H(0)=0$, and hence $\int R\,d\nu_p=\delta$.
The mean value inequality for the subharmonic function
$|F(\cdot,y)|^{\kappa/2}$ \cite[Theorem~17.3]{Rudin},
followed by Cauchy--Schwarz in $y$, gives
$M\le\sqrt M\int\sqrt g\,d\nu_p$. Consequently
\begin{equation}\label{hell}
 \int(\sqrt g-\sqrt M)^2\,d\nu_p\le\delta,
 \qquad \int|g-M|\,d\nu_p\le2\sqrt\delta .
\end{equation}
In particular $\int|H|\,d\nu_p\le3\sqrt\delta$.

For a nonnegative continuous subharmonic function $v$ on $\D$,
the Poisson inequality on the circle of radius $s=(1+|z|)/2$
and the monotonicity of circular means
\cite[Theorems~17.4--17.5]{Rudin} give
\[
 v(z)\le\frac{s+|z|}{s-|z|}(1-s^2)^{-\varepsilon}
              \int v\,d\nu_p,
 \qquad Vv\le C\int v\,d\nu_p .
\]
{The constant is absolute since $1<p\le2$. The functions
$R$ and $|H|$ are subharmonic, so
$VR\le C\delta$, $V|H|\le C\sqrt\delta$ and $|gV-V|\le C\sqrt\delta$.} Moreover $H\le M(V^{-1}-1)$ implies
$\nabla H(0)=0$. Since $|H|\le C\sqrt\delta$ on $|z|\le1/2$,
Cauchy's estimates for harmonic functions \cite[Theorem~2.4]{ABR}
and $H(0)=0$ give $|H(z)|\le C\sqrt\delta\,|z|^2$ on $|z|\le1/4$.
For $|z|\le1/4$, the Poisson kernel on the circle of radius $1/2$
dominates the constant $b=(1-2|z|)/(1+2|z|)$. Thus $F(z,y)$
is a convex combination of $F(0,y)$, with weight $b$, and
the integral of $F(\cdot,y)$ against a probability measure on that circle.
{By convexity of the nonnegative remainder of $|u|^\kappa$
at $u=a_y$, integration gives
\[
 R(z)\le(1-b)\sup_{|w|=1/2}R(w)\le C\delta |z|.
\]}

If $\delta=0$, \eqref{hell} gives $g=1$. If $\delta>0$, applying \eqref{eq:cut} with $t=M$ gives
$D_p(g)\ge{\delta^3/32}$: indeed $G_M(gV)=0$,
and $V\ge M+\delta/2$ on $|z|^2\le\delta/4$.
Let $r\in(0,1/12)$ be an absolute constant, to be chosen, and set
$t=(1-r^2)^p$. If $\delta\le c_1r^4$ for sufficiently
small absolute $c_1$, the supports of $G_t(gV)$ and $G_t(V)$
lie in $|z|<3r$, by $|gV-V|\le C\sqrt\delta$ and
$t-V\ge7r^2$ outside that disk.
Choose $r$ so small that $R\le\delta/2$ there.
Using the $1$-Lipschitz derivative of $G_t$,
\[
 G_t(gV)-G_t(V)
 \le G_t'(V)V(-\delta+H+R)+\tfrac12(gV-V)^2 .
\]
Upon integration against $d\tau$, the harmonic term vanishes
because its weight is radial. The local bounds for $R,H$ and
$d\tau\le2dA$ on $|z|<3r$ yield
\[
 \int[G_t(gV)-G_t(V)]\,d\tau
 \le-\tfrac{\delta}{2}\int G_t'(V)V\,d\tau
       +C(\delta^2r^2+\delta r^6).
\]
On $|z|\le r/2$, $V\ge1/2$ and $V-t\ge r^2/2$;
thus $\int G_t'(V)V\,d\tau\ge r^4/16$.
Decreasing $r$ and $c_1$ as necessary proves
$D_p(g)\ge{c\delta r^4}$ by \eqref{eq:cut}.
For $\delta>c_1r^4$, the bound $D_p(g)\ge\delta^3/32$ gives
$D_p(g)\ge{(c_1^2r^8/32)\delta}$.
By \eqref{hell},
\[
 \left(\int|g-1|\,d\nu_p\right)^2
 \le (2\sqrt\delta+\delta)^2\le9\delta\le C D_p(g).
\]
\end{proof}

The factor $X(z)=-\log(1-|z|^2)$ gives greater weight to points near
the boundary. Since $X$ is radial, the harmonic term in the expansion
of $g$ about the origin has integral zero against $X\,d\nu_p$.

\Needspace{9\baselineskip}
\begin{lemma}\label{escape-cost}
Let $1<p\le\kappa\le2$, $\varepsilon=p-1$, let $(Y,\eta)$ be a
probability space, and let $F\colon\D\times Y\to\C$ be bounded and
measurable, with $F(\cdot,y)$ analytic for every $y\in Y$.
Put $g(z)=\int_Y|F(z,y)|^\kappa\,d\eta(y)$ and assume
$\int_\D g\,d\nu_p=1$ and $(1-|z|^2)^pg(z)\le g(0)$ on $\D$.
Put $X(z)=-\log(1-|z|^2)$, $M=g(0)$, $\delta=1-M$, and define
\[
 \begin{aligned}
 H(z)&=\kappa\Re\int_Y
 |F(0,y)|^{\kappa-2}\overline{F(0,y)}(F(z,y)-F(0,y))\,d\eta(y),\\
 R(z)&=g(z)-M-H(z),
 \end{aligned}
\]
where the integrand is taken to be zero if $F(0,y)=0$.
\begingroup
For $4\le S_*\le4/\varepsilon$ put $E=\{g>S_*\}$.
Then $\int_E g\,d\nu_p\le4\delta$ and
\begin{equation}\label{eq:escape-new}
 \begin{aligned}
 \varepsilon^{-1}\int_{E^c} XR\,d\nu_p+
 \int_E g\log\frac1{gV}\,d\nu_p
 &\le C\varepsilon^{-2}D_p(g),\\
 \int_E X\,d\nu_p&\le C(1+\varepsilon^{-2}/S_*)D_p(g).
 \end{aligned}
\end{equation}
\endgroup
\end{lemma}
\begin{proof}
All integrals in $z$ are with respect to $\nu_p$. On $E$,
$\sqrt g-\sqrt M\ge\sqrt g/2$, so \eqref{hell} gives $\int_E g\le4\delta$.
With $a_y=F(0,y)$, H\"older's inequality gives
\[
 \begin{aligned}
 M+H(z)
 &=\kappa\Re\int_Y |a_y|^{\kappa-2}\bar a_y F(z,y)\,d\eta(y)-(\kappa-1)M\\
 &\le\kappa M^{1-1/\kappa}g(z)^{1/\kappa}-(\kappa-1)M .
 \end{aligned}
\]
The refinement of Young's inequality due to Kittaneh and Manasrah
\cite[Theorem~2.1]{KM}, with weight $1/\kappa$, gives for $x,y\ge0$
\begin{equation}\label{young}
 x+(\kappa-1)y-\kappa x^{1/\kappa}y^{1-1/\kappa}
 \ge(\kappa-1)(\sqrt x-\sqrt y)^2 .
\end{equation}
Taking $x=g(z)$ and $y=M$ gives $R\ge(\kappa-1)(\sqrt g-\sqrt M)^2$.
In particular $R\ge\varepsilon g/4$ on $E$.

Put $Z=pX$ on $E^c$ and $Z=pX-\log g$ on $E$. Then $Z\ge0$ since
$gV\le1$. Let $\Phi(x)=x\log x-x+1$.

\begingroup
On $[0,S_*]$ the quotient $\Phi(x)/(\sqrt x-1)^2$ is bounded
by $C(1+\log S_*)\le C/\varepsilon$ (the limit at $1$ is $2$).
{By \eqref{hell},
\[
 \int_{E^c}\Phi(g)\le C\delta/\varepsilon.
\]}
\endgroup
On $E$ we have $g-R=M+H\le2g^{1/\kappa}$. Therefore
\[
 \Phi(g)-R\log g\le2g^{1/\kappa}\log g
 \le\frac{2\kappa}{e(\kappa-1)}g,
\]
since $x^{-a}\log x$ has maximum $1/(ea)$ on $[1,\infty)$ for $a>0$.
Using $\int_E g\le4\delta$ and $\kappa-1\ge\varepsilon$, we obtain
\[
 \int\Phi(g)\le {C\delta/\varepsilon}+\int_E R\log g+
 \frac{2\kappa}{e(\kappa-1)}\int_E g
 \le\int_E R\log g+C'\delta/\varepsilon .
\]
Since $g-1=H+R-\delta$, $\int HX=0$ and $\int X=1/\varepsilon$, we get
\[
 \begin{aligned}
 D_p(g)&=p\int(g-1)X-\int\Phi(g)
       =p\int RX-p\delta/\varepsilon-\int\Phi(g),\\
 \int RZ&=p\int RX-\int_E R\log g
       \le D_p(g)+C\delta/\varepsilon .
 \end{aligned}
\]
\begingroup
Lemma~\ref{centered} gives $\delta\le CD_p(g)$, so
$\int RZ\le CD_p(g)/\varepsilon$. On $E^c$, $Z=pX$;
on $E$, $gZ\le4RZ/\varepsilon$ and
$pX=Z+\log g\le Z+g$.
In particular $\int_E Z\le S_*^{-1}\int_E gZ$.
Hence
\[
\begin{aligned}
 \varepsilon^{-1}\int_{E^c} XR+\int_E gZ
 &\le (1/(p\varepsilon)+4/\varepsilon)\int RZ
 \le C\varepsilon^{-2}D_p(g),\\
 \int_E X&\le p^{-1}\left(S_*^{-1}\int_E gZ+\int_E g\right)
 \le C(1+\varepsilon^{-2}/S_*)D_p(g).
\end{aligned}
\]
\endgroup
\end{proof}

\section{Proof of Lemma~\ref{path}}\label{sec:rotation}
\begingroup

If the variables indexed by $U$ are multiplied by the same
$\lambda\in\T$, the monomial $z^\alpha$ acquires the factor
$\lambda^{\sum_{j\in U}\alpha_j}$. Thus the sum in \eqref{weights}
is precisely the Fourier index for this rotation. The estimates below
depend on how close the maxima of the weighted marginals are to
the boundary of the disk.

\begin{lemma}\label{scale}
Let $U$ be a finite set and $w_j\in\D$ for $j\in U$.
Set $K_j=(1-|w_j|^2)^{-1}$ and, for $s\ge0$,
\[
 M_s=\sum_{j\in U}|w_j|^2\min(1,sK_j).
\]
Define $R\ge1$, $A_0$, $J$ and $c_j$ by
\begin{equation}\label{ranks}
 M_{1/R}=(\log R)^4,\quad A_0=R(1+\log R)^4,\quad
 J=\{j:K_j>R\},\quad c_j=(1+\log K_j)^{-4}.
\end{equation}
The first equation determines $R$ uniquely. For $R\ge e$ and $s\ge0$,
\begin{equation}\label{rankbounds}
 M_s\ge\tfrac1{16}A_0\min(s,1/R).
\end{equation}
For every $R\ge1$ so obtained,
\begin{equation}\label{scarce}
 \sum_{j\notin J}(K_j-1)\le A_0,\qquad
 \sum_{j\in J}c_j\le C .
\end{equation}
\end{lemma}

\begin{proof}
The function $R\mapsto M_{1/R}$ is continuous and nonincreasing and
tends to zero, while $(\log R)^4$ increases strictly from zero to
infinity. Hence there is a unique solution. Since $s\mapsto M_s$ is concave and nondecreasing, with $M_0=0$,
we have $M_s\ge\min(sR,1)(\log R)^4$; for $R\ge e$,
$(1+\log R)^4\le16(\log R)^4$.
Expanding the equation for $R$ gives
\[
 (\log R)^4=R^{-1}\sum_{j\notin J}(K_j-1)
                  +\sum_{j\in J}(1-K_j^{-1}).
\]
If $R=1$ then every $K_j=1$. Otherwise
$|J|\le(\log R)^4/(1-R^{-1})\le C(1+\log R)^4$.
Since $c_j\le(1+\log R)^{-4}$ on $J$, this proves \eqref{scarce}.
\end{proof}

Fix $1<p\le\kappa\le2$ and set $\varepsilon=p-1$.
Recall that $d\nu_p=(p-1)(1-|z|^2)^{p-2}\,dA$ and that
$D_p$ is given by \eqref{deficit}.
For a finite set $U$, let $F\colon\D^U\to\C$ be an analytic polynomial with
$\int_{\D^U}|F|^\kappa\,d\nu_p^U=1$. Define
\[
 q(y)=|F(y)|^\kappa,\qquad
 \qmeasure(B)=\int_B q(y)\,d\nu_p^U(y)
 \quad(B\subseteq\D^U\text{ measurable}).
\]
The measure $\qmeasure$ is a probability measure.
For $\lambda\in\T$ write $\lambda y=(\lambda y_j)_{j\in U}$. Define
\[
 \mathcal A\colon L^1(\nu_p^U)\to L^1(\nu_p^U),\qquad
 (\mathcal A f)(y)=\int_\T f(\lambda y)\,d\sigma(\lambda).
\]
Put
$\bar q=\mathcal A q$ and $I(q)=D_p(\bar q)-D_p(q)$.

For $w\in\D$ define
$\varphi_w,\psi_w\colon\D\to\D$ by
\[
 \varphi_w(z)=\frac{w+z}{1+\bar w z},\qquad
 \psi_w(z)=\varphi_w^{-1}(z)=\frac{z-w}{1-\bar w z}.
\]
\Needspace{6\baselineskip}
{The identity
\[
 1-|\varphi_w(z)|^2=(1-|w|^2)(1-|z|^2)/|1+\bar w z|^2
 =|\varphi_w'(z)|(1-|z|^2)
\]
gives}
\[
 d\tau(\varphi_w(z))
 =\frac{|\varphi_w'(z)|^2\,dA(z)}{(1-|\varphi_w(z)|^2)^2}=d\tau(z),
 \qquad d\nu_p(\varphi_w(z))=|\varphi_w'(z)|^p\,d\nu_p(z).
\]

{We take powers of $\varphi_w'$ and $\psi_w'$ using logarithms real at
zero. By the chain rule and the value at zero,
\[
 (\psi_w'\circ\varphi_w)^{p/\kappa}(\varphi_w')^{p/\kappa}=1.
\]}

For $j\in U$ write $y=(y_j,y')$ and define $g_j\colon\D\to[0,\infty)$ by
\[
 g_j(z)=\int_{\D^{U\setminus\{j\}}}|F(z,y')|^\kappa\,
d\nu_p^{U\setminus\{j\}}(y').
\]

By Fubini's theorem, $\int g_j\,d\nu_p=1$ for every $j\in U$.
The function $z\mapsto (1-|z|^2)^pg_j(z)$ extends continuously to
$\overline\D$ and vanishes on $\T$. For each $j$, choose and fix a
maximizer $w_j\in\D$ for the given $F$. Set
\[
 \varphi_j=\varphi_{w_j},\qquad
 \psi_j=\psi_{w_j},\qquad
 \widetilde g_j(z)=|\varphi_j'(z)|^p g_j(\varphi_j(z)).
\]
Write $X_j=-\log(1-|y_j|^2)$ and set
\begin{equation}\label{centers}
 K_j=(1-|w_j|^2)^{-1},\quad
 E_j=\{y_j:\widetilde g_j(\psi_j(y_j))>4\},\quad
 L=\sum_jD_p(g_j) .
\end{equation}
Equivalently, $E_j=\{z:g_j(z)>4|\psi_j'(z)|^p\}$.
We also denote $\{y\in\D^U:y_j\in E_j\}$ by $E_j$.
Put $\eta_j=\|\widetilde g_j-1\|_{L^1(\nu_p)}$ and take
$R,A_0,J,c_j,M_s$ as in Lemma~\ref{scale}.

Write $r(y)=\prod_{j\in U}g_j(y_j)$ and let
$\Phi_j(t)=\int_\D\sqrt{g_j(z)g_j(e^{it}z)}\,d\nu_p(z)$.

For $s>0$ define $P_s\colon\T\to(0,\infty)$ by
\[
 P_s(\xi)=\frac{1-e^{-2s}}{|1-e^{-s}\xi|^2}
 =\sum_{l\in\mathbb Z}e^{-s|l|}\xi^l\qquad(\xi\in\T).
\]
Write $\sigma_U$ for normalized Haar measure on $\T^U$ and
$\zeta y=(\zeta_jy_j)_{j\in U}$. For $1\le r\le\infty$, define
$T_s\colon L^r(\nu_p^U)\to L^r(\nu_p^U)$ by
\begin{equation}\label{poisson-operator}
 T_s f(y)=\int_{\T^U} f(\zeta y)
    \prod_{j\in U}P_s(\zeta_j)\,d\sigma_U(\zeta).
\end{equation}

On $\D^U\times\T^U$ we write $y'=\zeta y$ and
\begin{equation}\label{paired}
 d\rho_s(y,\zeta)=d\nu_p^U(y)\prod_{j\in U}P_s(\zeta_j)\,d\sigma_U(\zeta).
\end{equation}
The measure $\rho_s$ is a probability measure invariant under
$(y,\zeta)\mapsto(\zeta y,\bar\zeta)$.
For every integrable $f$ on $\D^U$ we have
$\int f(y)\,d\rho_s=\int f(y')\,d\rho_s=\int f\,d\nu_p^U$.

Define $\Jmap,\Mmap\colon\C\to\C$ by
$\Jmap(z)=|z|^{\kappa-2}z$ and $\Mmap(z)=|z|^{\kappa/2-1}z$ for $z\ne0$,
with $\Jmap(0)=\Mmap(0)=0$. Write
\begin{equation}\label{maps}
 G=\Mmap(F),\qquad |G|^2=q,\qquad
 \mathcal B_s=\int\overline{\Jmap(F)}\,T_s F\,d\nu_p^U.
\end{equation}
Jensen's inequality and rotation invariance show that $T_s$ is a
contraction on $L^r(\nu_p^U)$ for $1\le r\le\infty$.
It is self-adjoint on $L^2(\nu_p^U)$ by symmetry of \eqref{paired}.
By the Fourier expansion of the Poisson kernel
\cite[Chapter~2, Example~5]{SS}, its multiplier at the angular frequency
$k\in\mathbb Z^U$ is
$e^{-s\sum_j|k_j|}$. Hence
\[
 T_s=T_{s/2}^2,\qquad
 \langle f,T_sf\rangle=\|T_{s/2}f\|_2^2,\qquad
 T_sF(y)=F(e^{-s}y)
\]
for analytic polynomials $F$ in the last identity.

{For measurable $u\colon\D^U\to[0,\infty)$ with $\int u\,d\nu_p^U=1$, put
\[
 \mathcal H_s(u)=\langle\sqrt u,T_s\sqrt u\rangle
 =\int\sqrt{u(y)u(y')}\,d\rho_s.
\]
Then $0\le\mathcal H_s(u)=\|T_{s/2}\sqrt u\|_2^2\le1$.}
For $|U|=1$, the same definition applies to nonnegative functions
on $\D$ of integral one with respect to $\nu_p$.
$q(y)>0$ implies $\bar q(y)>0$ and $g_j(y_j)>0$ for every $j$.
We have
\begin{equation}\label{ratios}
 \int\log(q/\bar q)\,d{\qmeasure}=I(q),\qquad
 \int\log(q/r)\,d{\qmeasure}=L-D_p(q)\le L .
\end{equation}

{The first identity follows from rotation invariance of $\log(\bar qV_U)$.
For the second, integrate the terms depending on $y_j$ over the
remaining coordinates and use Lemma~\ref{local}. Boundedness and
$\int X\,d\nu_p=1/\varepsilon$ ensure finiteness of the integrals
(see also \cite[Section~2.5]{PW}).}

For $v=\bar q$ or $v=r$ and measurable $h\ge1$, the Donsker--Varadhan
inequality \cite[Section~4.3]{PW} applied to $\log h$ gives
\begin{equation}\label{angulartest}
 \int\log h\,d\qmeasure
 \le \int\log(q/v)\,d\qmeasure+\log\int hv\,d\nu_p^U .
\end{equation}
For unbounded $h$ use $\min(h,n)$ and monotone convergence.

The change of variables $y_j=\varphi_j(z)$ moves the maximum of
the weighted marginal to the origin and leaves its deficit unchanged.

\begin{lemma}\label{marginal-normalization}
With the preceding notation, for every $j\in U$,
\[
 \int_\D\widetilde g_j\,d\nu_p=1,\qquad
 V\widetilde g_j\le\widetilde g_j(0),\qquad
 D_p(\widetilde g_j)=D_p(g_j),
\]
where $V(z)=(1-|z|^2)^p$. Moreover,
\[
 \eta_j^2+1-\widetilde g_j(0)\le C D_p(g_j),\qquad
 \qmeasure(E_j)\le4(1-\widetilde g_j(0)).
\]
In particular,
\begin{equation}\label{escapeinput}
 \sum_j(\eta_j^2+\qmeasure(E_j))\le CL.
\end{equation}
\end{lemma}
\begin{proof}
Fix $j\in U$, write $y=(y_j,y')$ and $d\eta=d\nu_p^{U\setminus\{j\}}$. Then
\[
 \widetilde g_j(z)=\int_{\D^{U\setminus\{j\}}}
 \left|(\varphi_j'(z))^{p/\kappa}F(\varphi_j(z),y')\right|^\kappa d\eta(y').
\]
For $V(z)=(1-|z|^2)^p$, the choice of $w_j$ gives
\[
 \widetilde g_j(z)V(z)=(g_jV)(\varphi_j(z))
 \le(g_jV)(w_j)=\widetilde g_j(0).
\]
Under the substitution $u=\varphi_j(z)$ we have
$\widetilde g_j(z)\,d\nu_p(z)=g_j(u)\,d\nu_p(u)$. Thus
$\int_\D\widetilde g_j\,d\nu_p=1$ and
\[
 D_p(\widetilde g_j)
 =-\int_\D g_j(u)\log\big(g_j(u)V(u)\big)\,d\nu_p(u)-\frac p\varepsilon
 =D_p(g_j).
\]
Lemmas~\ref{centered} and~\ref{escape-cost} now give
\[
 \eta_j^2+1-\widetilde g_j(0)\le C D_p(g_j),\qquad
 \qmeasure(E_j)=\int_{\{\widetilde g_j>4\}}\widetilde g_j\,d\nu_p
 \le4(1-\widetilde g_j(0)).
\]
Summing over $j$ gives \eqref{escapeinput}.
\end{proof}

For each fixed rotation, the inner product of $\sqrt r$ with the rotated
function factors into one-dimensional inner products.

\begin{lemma}\label{overlap}\label{correlation}
Let $1<p\le\kappa\le2$, let $U$ be finite, and let $F$ be an analytic
polynomial on $\D^U$ with $\int|F|^\kappa\,d\nu_p^U=1$, where $\nu_p$ is given by
\eqref{bergman-measure}. For each $j\in U$ write $y=(y_j,y')$. With $D_p$
as in \eqref{deficit}, put
\[
 \begin{gathered}
 g_j(z)=\int_{\D^{U\setminus\{j\}}}|F(z,y')|^\kappa\,d\nu_p^{U\setminus\{j\}}(y'),\\
 r(y)=\prod_{j\in U}g_j(y_j),\qquad L=\sum_{j\in U}D_p(g_j).
 \end{gathered}
\]
For each $j\in U$ choose a maximizer $w_j$ of $(1-|z|^2)^pg_j(z)$
on $\D$, and define $A_0$ as in Lemma~\ref{scale}.
Let $\mathcal A h(y)=\int_\T h(\lambda y)\,d\sigma(\lambda)$ and set
\[
 \mathcal B_s=\int_{\D^U}|F(y)|^{\kappa-2}\overline{F(y)}F(e^{-s}y)
 \,d\nu_p^U(y),
\]
with the integrand zero where $F(y)=0$. Then
\[
 \sqrt{A_0}\int\sqrt r\,\mathcal A\sqrt r\,d\nu_p^U\le C e^{CL},\qquad \int_{1/A_0}^1|\mathcal B_s|\,\frac{ds}{s}\le C(1+L).
\]
\end{lemma}
\begin{proof}
By Lemma~\ref{marginal-normalization}, \eqref{escapeinput} holds.
Since $r$ is a product, Fubini's theorem gives
\[
 \int\sqrt r\,\mathcal A\sqrt r\,d\nu_p^U
 =\int_{-\pi}^{\pi}\prod_j\Phi_j(t)\,\frac{dt}{2\pi}.
\]
For an analytic function $f$ bounded by one on $\D$ the mean value
property gives
\[
 \left|\int f g_j\,d\nu_p-f(w_j)\right|
 =\left|\int(f\circ\varphi_j)(\widetilde g_j-1)\,d\nu_p\right|\le\eta_j .
\]

Apply this bound to $\psi_j(e^{it}z)$ and $\psi_j(z)$ and change
variables in the first integral. Since $\psi_j(w_j)=0$,
\[
 |\psi_j(e^{it}w_j)|
 \le 2\eta_j+\int_\D |g_j(e^{-it}z)-g_j(z)|\,d\nu_p(z)
 \le 2\eta_j+2\sqrt{2(1-\Phi_j(t))}.
\]
For the second inequality, use the comparison of total variation
and Hellinger distance \cite[(8)]{GS} for the densities
$g_j(e^{-it}\cdot)$ and $g_j$, whose squared Hellinger distance is
$2-2\Phi_j(t)$.
{From $\psi_j(z)=(z-w_j)/(1-\bar w_jz)$,}
\[
|\psi_j(e^{it}w_j)|^2
=\frac{|w_j|^2|1-e^{it}|^2}{|1-|w_j|^2e^{it}|^2}
=\frac{|w_j|^2|1-e^{it}|^2}{(1-|w_j|^2)^2+|w_j|^2|1-e^{it}|^2}.
\]
Squaring the bound for $|\psi_j(e^{it}w_j)|$ and using
$|1-e^{it}|\ge2|t|/\pi$ for $|t|\le\pi$, we get, with $a_j=|w_j|^2$,
\begin{equation}\label{affinity}
 1-\Phi_j(t)\ge c\,\frac{a_j|1-e^{it}|^2}
  {(1-a_j)^2+a_j|1-e^{it}|^2}-C\eta_j^2
 \ge c'a_j\min(1,K_j^2 t^2)-C\eta_j^2 .
\end{equation}
Since $\Phi_j\le\exp(-(1-\Phi_j))$ and $K_j^2\ge K_j$,
{\eqref{escapeinput} gives
\[
 \prod_j\Phi_j(t)\le\exp(CL-cM_{t^2})
\]
for $|t|\le\pi$.}
For $R<e$ we have $A_0\le16e$ and
$\int_{-\pi}^{\pi}e^{-cM_{t^2}}\,dt\le2\pi\le C/\sqrt{A_0}$.
For $R\ge e$, we have $M_{t^2}\ge A_0t^2/16$ for
$|t|\le R^{-1/2}$ and $M_{t^2}\ge M_{1/R}=(\log R)^4$ otherwise. Hence
\[
 \int_{-\pi}^{\pi}e^{-cM_{t^2}}\,dt
 \le\int_{\mathbb R}e^{-cA_0t^2/{16}}\,dt+2\pi e^{-c(\log R)^4}
 \le C A_0^{-1/2},
\]
since {$A_0=R(1+\log R)^4$}.

By subharmonicity in each variable,
$|T_sF|^{\kappa/2}\le T_s\sqrt q$. Thus H\"older's inequality
and $\kappa\le2$ give
\[
 |\mathcal B_s|\le\|T_sF\|_\kappa
 \le\|T_s\sqrt q\|_2^{2/\kappa}
 =\mathcal H_{2s}(q)^{1/\kappa}\le\mathcal H_s(q)^{1/2}\le1.
\]
If $R<e$, the integral of $|\mathcal B_s|$ over $[1/A_0,1]$
with respect to $ds/s$ is at most {$\log A_0\le\log(16e)$}.
Suppose $R\ge e$. Then $M_s>0$ for $s>0$.

For $0<s\le1$ and $|t|\le\pi$, the formula for the Poisson kernel
gives $P_s(e^{it})\ge c s/(s^2+t^2)$. Put $u=\max(s,1/K_j)$.
On $[u,2u]\subset[0,\pi]$ we have $K_j^2 t^2\ge1$, and
$\int_u^{2u}P_s(e^{it})\,dt\ge cs/u$.
Integrating \eqref{affinity} against the Poisson kernel gives
\[
 1-\mathcal H_s(g_j)
 \ge c|w_j|^2\min(1,sK_j)-C\eta_j^2.
\]

By Fubini's theorem, $\mathcal H_s(r)$ is the product of
the one-variable integrals. Using $1-x\le e^{-x}$
and \eqref{escapeinput}, we obtain
\[
 \mathcal H_s(r)=\prod_j\mathcal H_s(g_j)
 \le\exp\Big(C\sum_j\eta_j^2-c\sum_j |w_j|^2\min(1,sK_j)\Big)
 \le e^{CL-cM_s}.
\]
Let $B=\{(y,\zeta):r(y)\le r(y')\}$ and $a_s=\int_B q(y)\,d\rho_s$.
Interchanging $y$ and $y'$ sends $B^c$ into $B$. Hence
\[
 \mathcal H_s(q)\le2\int_B\sqrt{q(y)q(y')}\,d\rho_s
 \le2\sqrt{a_s}\left(\int q(y')\,d\rho_s\right)^{1/2}=2\sqrt{a_s}.
\]
On $B$ we have $r(y)\le\sqrt{r(y)r(y')}$, so
$\int_B r(y)\,d\rho_s\le\mathcal H_s(r)$. Apply the Donsker--Varadhan
inequality to $cM_s\mathbf1_B$ with probability measures
$q(y)\,d\rho_s$ and $r(y)\,d\rho_s$. Their relative entropy is at most
$L$ by \eqref{ratios}. Hence
\[
 cM_s a_s\le L+\log\left(1+(e^{cM_s}-1)\int_B r(y)\,d\rho_s\right)
 \le L+\log(1+e^{CL})\le C'(1+L).
\]

Since $|\mathcal B_s|^4\le4a_s$, this gives, for $D=C(1+L)\ge1$,
\begin{equation}\label{decay}
 |\mathcal B_s|\le \min\{1,(D/M_s)^{1/4}\}
\end{equation}
for $0<s\le1$.

By \eqref{rankbounds} and \eqref{decay}, using $u=sA_0$ for $s\le1/R$
and the monotonicity of $M_s$ for $s\ge1/R$, we obtain
\[
 \int_{1/A_0}^1|\mathcal B_s|\,\frac{ds}{s}
 \le ({16}D)^{1/4}\int_1^\infty u^{-5/4}\,du
      +D^{1/4}\frac{\log R}{M_{1/R}^{1/4}}={9}D^{1/4}.
\]
\end{proof}

The two choices of $v$ in \eqref{angulartest} serve different purposes.
For $v=r$ the first term on the right is at most $L$, and the product
structure allows us to use Lemma~\ref{overlap}. For $v=\bar q$ the
first term is exactly $I(q)$, and the second involves a rotation
invariant density.

\begin{lemma}\label{escapeKL}
Let $1<p\le\kappa\le2$, $\varepsilon=p-1$, and let $F$ be an analytic
polynomial on $\D^U$ with $\int |F|^\kappa\,d\nu_p^U=1$ for the measure \eqref{bergman-measure}.
With $D_p$ as in \eqref{deficit}, put $q=|F|^\kappa$, $d\qmeasure=q\,d\nu_p^U$,
$\bar q(y)=\int_\T q(\lambda y)\,d\sigma(\lambda)$ and
$I(q)=D_p(\bar q)-D_p(q)$.
For $j\in U$ write $y=(y_j,y')$, put
$g_j(z)=\int q(z,y')\,d\nu_p^{U\setminus\{j\}}(y')$, and choose a maximizer $w_j$ of $(1-|z|^2)^pg_j(z)$. Let $L=\sum_jD_p(g_j)$
and take $K_j,A_0,J,c_j$ as in Lemma~\ref{scale}. Put
$\psi_j(z)=(z-w_j)/(1-\bar w_jz)$ and
$E_j=\{z:g_j(z)>4|\psi_j'(z)|^p\}$.
For $y\in\D^U$ put $X_j=-\log(1-|y_j|^2)$ and
\[
 W_1=\tfrac12\log A_0,\qquad
 W_2=\max_{\substack{j\in J\\y_j\notin E_j}}(\log(K_jc_j^5))_+,
 \qquad W_3=\max_{j:y_j\in E_j}X_j,
\]

where empty maxima are zero. Set
\begin{equation}\label{maxweight}
 W=\max\{W_1,W_2,W_3\}.
\end{equation}
Then
\[
 {\int W\,d{\qmeasure}\le I(q)+C(1+\varepsilon^{-2}L)} .
\]
\end{lemma}
\begin{proof}
Put $v_j=|\psi_j'|$, $u_j=(1-|z|^2)^\varepsilon g_j$,
and define
\[
 h=1+\frac{\sqrt r}{\mathcal A\sqrt r}
       +\sum_{j\in J}c_jv_j(y_j)
       +\sum_j\mathbf1_{E_j}u_j(y_j).
\]
The quotient is zero when its denominator is zero.
By \eqref{angulartest},
\begin{equation}\label{three-tests}
 \int W\,d\qmeasure\le I(q)+\log\int h\bar q\,d\nu_p^U
       +\sum_{i=1}^3\int(W_i-\log h)_+\,d\qmeasure.
\end{equation}
The rotation average of $\sqrt r/\mathcal A\sqrt r$ is at most one.
Since $\bar q$ is invariant under rotations and has integral one,
the integral of the quotient against $\bar q$ is at most one.
On $\{r>0\}$ we have $r/h\le\sqrt r\,\mathcal A\sqrt r$.
Applying \eqref{angulartest} with $v=r$ and using Lemma~\ref{overlap} gives
\[
 \begin{aligned}
 \int(W_1-\log h)_+\,d\qmeasure
 &\le\int\log(1+\sqrt{A_0}/h)\,d\qmeasure\\
 &\le L+\log\left(1+\sqrt{A_0}\int\sqrt r\,\mathcal A\sqrt r\,d\nu_p^U\right)
 \le C(1+L).
 \end{aligned}
\]

\smallskip

{For $W_2$, the Poisson kernel identity gives
\[
 \mathcal A v_j=(1-|w_j|^2)/(1-|w_jy_j|^2)\le1,
\]
so the integral of the sum over $J$ in $h$ is at most $\sum_{j\in J}c_j\le C$.}
Under $y_j=\varphi_j(z)$,
$v_j(\varphi_j(z))=K_j|1+\bar w_jz|^2$. Thus
\[
 \int_{E_j^c}(K_j/v_j)^{1/4}\,d\qmeasure
 =\int_{\{\widetilde g_j\le4\}}
 \frac{\widetilde g_j(z)}{|1+\bar w_jz|^{1/2}}\,d\nu_p(z)\le C.
\]
Indeed $|1+ae^{it}|\ge|\sin t|$ for $0\le a\le1$ and
$|\sin t|^{-1/2}$ is integrable. When $K_jc_j^5>1$,
{$h\ge c_jv_j$ gives
\[
 (K_jc_j^5/h)^{1/4}\le c_j(K_j/v_j)^{1/4}.
\]}
Terms with $K_jc_j^5\le1$ contribute zero to the positive
part. Taking the maximum, then summing these bounds, yields
\[
 \int\exp((W_2-\log h)_+/4)\,d\qmeasure
 \le1+C\sum_{j\in J}c_j\le C.
\]
Jensen's inequality gives $\int(W_2-\log h)_+\,d\qmeasure\le C$.

\smallskip
Integrating $\bar q$ in all coordinates except $y_j$ gives the circular mean
\[
 A_j(|z|)=\int_\T g_j(|z|\zeta)\,d\sigma(\zeta).
\]
Since $g_j$ is subharmonic (by the mean value inequality
and Fubini's theorem), $A_j$ is nondecreasing
\cite[Theorems~17.3 and~17.5]{Rudin}. Since $\int A_j\,d\nu_p=1$,
$A_j(t)(1-t^2)^\varepsilon\le1$ by integration on $\{|z|\ge t\}$.
Therefore
\[
 \int\sum_j\mathbf1_{E_j}u_j(y_j)\bar q\,d\nu_p^U
 \le\sum_j\int_{E_j}g_j\,d\nu_p
 =\sum_j\qmeasure(E_j)\le CL
\]
by \eqref{escapeinput}.
When $y_j\in E_j$, $h\ge u_j(y_j)$ and
\[
 X_j-\log h\le X_j-\log u_j(y_j)
 =pX_j-\log g_j(y_j)=\log\frac1{g_j(y_j)V(y_j)} .
\]
The right side is nonnegative by Lemma~\ref{local}. Bounding the maximum
in $W_3$ by the sum over these indices and using Lemma~\ref{escape-cost} gives
\[
 \begin{aligned}
 \int(W_3-\log h)_+\,d\qmeasure
 &\le\sum_j\int_{E_j}g_j\log\frac1{g_jV}\,d\nu_p\\
 &=\sum_j\int_{\{\widetilde g_j>4\}}\widetilde g_j\log\frac1{\widetilde g_j V}\,d\nu_p
 \le C\varepsilon^{-2}L .
 \end{aligned}
\]

By \eqref{three-tests},
\[
 \int W\,d\qmeasure
 \le I(q)+\log(C(1+L))+C(1+L)+C+C\varepsilon^{-2}L
 \le I(q)+C'(1+\varepsilon^{-2}L).
\]
\end{proof}

\endgroup

\begingroup

\begingroup
\begingroup

\begin{lemma}\label{lem:regularized}
Let $(X,\mu)$ and $(Y,\eta)$ be probability spaces, let $a,\chi$ be
indicators on $X$ with $a\chi=0$, and let $d\in\{0,1\}$.
Suppose $G=uB+Z\in L^2(\mu\otimes\eta)$, where $B\in L^2(\mu)$,
$u\in L^2(\eta)$, $\|u\|_{L^2(\eta)}\le1$, and $Z\in L^2(\mu\otimes\eta)$.
Put $e=\chi B$, $\rho=\|\chi Z\|_{L^2(\mu\otimes\eta)}^2$,
$b=a+d\chi$, and define $Q\colon L^2(\mu)\to L^2(\mu)$ by
\begin{equation}\label{regularized-operator}
 Qv=av+d\frac{\langle v,e\rangle}{\|e\|_2^2+\rho}\,e,
 \qquad P=Q\otimes I .
\end{equation}
Here $P$ acts on $L^2(\mu\otimes\eta)$, and $I$ denotes the identity.
Norms and inner products are in the corresponding $L^2$ spaces,
with inner products linear in the first argument.
A quotient with zero denominator is taken to be zero.
Then $0\le P\le b\le I$, where $b$ acts by multiplication, and
there exists $\xi\in L^2(\eta)$ such that $PG=aG+d\xi e$ and
\begin{equation}\label{projectionerror}
 0\le r:=\langle(b-P)G,G\rangle\le2d\rho,
 \qquad \|\xi\|_{L^2(\eta)}^2\le2.
\end{equation}
\end{lemma}
\begin{proof}
The two summands in $Q$ act on orthogonal subspaces. The second
has eigenvalue $d\|e\|_2^2/(\|e\|_2^2+\rho)$ on the span of $e$
(if $e\ne0$). Thus $0\le P\le b$.
Put $N=\|e\|_2^2+\rho$. For $N>0$ the function
$\xi(y)=\langle G(\cdot,y),e\rangle/N$ belongs to $L^2(\eta)$ and minimizes
\[
 \mathcal F(\omega)=\|\chi G-\omega e\|_2^2+\rho\|\omega\|_{L^2(\eta)}^2 .
\]
{Completing the square gives
\[
 \mathcal F(\omega)=\mathcal F(\xi)+N\|\omega-\xi\|_{L^2(\eta)}^2.
\]
By the definition of $P$,
\[
 r=d(\|\chi G\|_2^2-N\|\xi\|_{L^2(\eta)}^2)=d\mathcal F(\xi).
\]}
Since $\chi G=ue+\chi Z$, we have
\[
 r\le d\mathcal F(u)
 =d\rho(1+\|u\|_{L^2(\eta)}^2)\le2d\rho,
 \qquad \rho\|\xi\|_{L^2(\eta)}^2\le\mathcal F(\xi)\le2\rho .
\]
If $\rho=0<N$, then $\xi=u$. If $N=0$, then $e=0$ and $\chi G=0$;
we take $\xi=0$.
\end{proof}

\endgroup
For $B\in L^2(\nu_p^U)$ let $B_k$ denote its angular Fourier component
of index $k\in\mathbb Z^U$. For $t\ge0$ and $s=e^{-t}$ define
\[
 \mathcal E_t(B)=\langle B,B-T_sB\rangle,\quad
 \mathcal E_{j,t}(B)=\sum_k(1-e^{-s|k_j|})\|B_k\|_2^2,\quad
 \mathcal D_j(B)=\sum_k |k_j|\|B_k\|_2^2.
\]
{By Parseval's identity, $\mathcal E_t(B)$ is the sum of
$(1-e^{-s\sum_j|k_j|})\|B_k\|_2^2$ over $k\in\mathbb Z^U$.
The square roots of these quadratic forms are seminorms where
the forms are finite, and}
\begin{equation}\label{difference}
 \mathcal E_t(B)\le\min\{\|B\|_2^2,\sum_j\mathcal E_{j,t}(B)\},\qquad
 \mathcal E_{j,t}(B)\le\min\{\|B\|_2^2,e^{-t}\mathcal D_j(B)\}.
\end{equation}
Indeed $1-\prod_j u_j\le\sum_j(1-u_j)$ for $0\le u_j\le1$.

\begin{lemma}\label{lem:radial-multiplier}
Fix $j\in U$ and $T\ge0$. Let $m_t=m_t(|y_j|)$ be a jointly measurable
family of characteristic functions and put $v=\int_T^\infty e^{-t}m_t\,dt$.
If $B\in L^2(\nu_p^U)$ has a weak angular derivative on almost every
circle in the $j$th variable and $v\partial_{\theta_j}B\in L^2(\nu_p^U)$,
then
\begin{equation}\label{radialmult}
 \int_T^\infty\mathcal E_{j,t}(m_t B)\,dt
 \le \|B\|_2\,\|v\partial_{\theta_j}B\|_2 .
\end{equation}
\end{lemma}
\begin{proof}
Since $m_t$ is radial, $(m_t B)_k=m_t B_k$. Using
$1-e^{-x}\le x$ for $x\ge0$ and Tonelli's theorem, we obtain
\[
 \int_T^\infty\mathcal E_{j,t}(m_t B)\,dt
 \le \sum_k |k_j|\int v|B_k|^2\,d\nu_p^U
 \le \Big(\sum_k\|B_k\|_2^2\Big)^{1/2}
      \Big(\sum_k k_j^2\|v B_k\|_2^2\Big)^{1/2}.
\]
The last factor is $\|v\partial_{\theta_j}B\|_2$ by Parseval's identity.
\end{proof}

\begin{lemma}\label{lem:weighted-green}
Let $1<p\le\kappa\le2$ and let $f$ be analytic in a neighborhood of
$\overline\D$. Put $h(z)=1-|z|^2$. Then, almost everywhere on $\D$,
\begin{equation}\label{greenid}
 |\nabla\Mmap(f)|^2
 =c_\kappa\Delta |f|^\kappa,\qquad
 c_\kappa=\frac14+\frac1{\kappa^2}.
\end{equation}
Here the squared gradient is the sum of the squared moduli of the two
real partial derivatives.
\begin{equation}\label{weightedgreen}
 \int_\D h^2|\nabla\Mmap(f)|^2\,d\nu_p
 \le 4c_\kappa p(p-1)
 \left(\int_\D |f|^\kappa\,d\nu_p-|f(0)|^\kappa\right).
\end{equation}
\end{lemma}
\begin{proof}
The classical formula $\Delta|f|^\kappa=\kappa^2|f|^{\kappa-2}|f'|^2$
(see \cite[Theorem~1.A]{Pav}) holds off the zeros of $f$.
Writing $f=r e^{i\phi}$ there,
the Cauchy--Riemann equations give $|\nabla r|=r|\nabla\phi|=|f'|$.
Thus the two sides are $(1+\kappa^2/4)|f|^{\kappa-2}|f'|^2$.
The formula for $\Delta|f|^\kappa$ also holds distributionally. At a zero of order $l$
the density is $O(|z-z_0|^{l\kappa-2})$, and the flux of
$\nabla |f|^\kappa$ across a circle of radius $a$ is $O(a^{l\kappa})$.
The case $f\equiv0$ is immediate.
By \eqref{greenid} and Green's formula the left side of
\eqref{weightedgreen} equals
\[
 c_\kappa(p-1)\int_\D |f|^\kappa\Delta h^p\,dA
 =4p c_\kappa\int_\D (|f|^\kappa-|f(0)|^\kappa)
                  (p|z|^2-1)\,d\nu_p(z).
\]
Indeed $h^p$ and its normal derivative vanish on $\T$, and
$\Delta h^p=4p h^{p-2}(p|z|^2-1)$ is integrable. The circular means
of $|f|^\kappa-|f(0)|^\kappa$ are nonnegative by subharmonicity.
We may therefore replace $p|z|^2-1$ by its upper bound $p-1$.
\end{proof}

\begin{lemma}\label{lem:scalar-remainder}
Let $1<p\le\kappa\le2$ and $\varepsilon=p-1$. For the maps $\Mmap$ and
$\Jmap$ defined before \eqref{maps}, and for $u,a\in\C$,
\begin{equation}\label{scalar-remainder}
 |\Mmap(u)-\Mmap(a)|^2
 \le\frac{2}{\varepsilon}
 \left(|u|^\kappa-|a|^\kappa-\kappa\Re(\overline{\Jmap(a)}(u-a))\right)
 \qquad(u,a\in\C)
\end{equation}
\end{lemma}
\begin{proof}
For $ua\ne0$ both sides are
affine in the cosine of the phase difference. At cosine $1$ use
\eqref{young} with $x=|u|^\kappa$, $y=|a|^\kappa$; at cosine $-1$
use $x+(\kappa-1)y\ge(\kappa-1)(\sqrt x+\sqrt y)^2/2$.
The inequality extends to $ua=0$ by continuity.
\end{proof}

With $K_j,E_j,R,A_0$ as in \eqref{centers} and \eqref{ranks}, set
\begin{equation}\label{cutlevels}
 H_0=\log(e/\varepsilon),\quad T=H_0+\log A_0,\qquad
 \lambda(x)=H_0+x+4\log(1+x)\quad(x\ge0).
\end{equation}
Thus $T=\lambda(\log R)$ and $1\le\lambda'\le5$.
Let $E'_j=\{y_j:\widetilde g_j(\psi_j(y_j))>4/\varepsilon\}\subset E_j$
and set
\begin{equation}\label{eq:cut-masks}
 \begin{gathered}
 t_j=\max(T,\lambda(\log K_j)),\quad
 a_{j,t}=\mathbf1_{\{\lambda(X_j)\le t\}},\quad d_{j,t}=\mathbf1_{\{t\ge t_j\}},\\
 b_{j,t}=a_{j,t}+d_{j,t}(1-a_{j,t})\mathbf1_{(E'_j)^c},
 \qquad B_t=\prod_j b_{j,t}.
 \end{gathered}
\end{equation}

\begin{lemma}\label{lem:integrated-contractions}
For $F$ and the fixed choices $w_j$ above, there are positive contractions $P_{j,t}$ for
$j\in U$ and $t\ge T$, each acting only on coordinate $j$, with
$0\le P_{j,t}\le b_{j,t}\le I$. For each fixed vector their action is
measurable in $t$. Put
$r_{j,t}=\langle(b_{j,t}-P_{j,t})G,G\rangle$. Then
\begin{align}
 \sum_{j\in U}\int_T^\infty r_{j,t}\,dt
 &\le C\varepsilon^{-2}L,\label{intprojectionerror}\\
 \sum_{j\in U}\int_T^\infty\mathcal E_{j,t}(P_{j,t}G)\,dt
 &\le C(\varepsilon^{-1}L+\varepsilon).\label{intprojectedenergy}
\end{align}
\end{lemma}
\begin{proof}
Fix $j\in U$ and write $z=y_j$, $\widehat y=(y_i)_{i\ne j}$ and
$d\eta=d\nu_p^{U\setminus\{j\}}$. Put $w=w_j$ and $\psi=\psi_j$.
Put $\zeta=\psi(z)$, $h_z=1-|z|^2$ and
$h_\zeta=1-|\zeta|^2=h_z|\psi'(z)|$. For fixed $\widehat y$ define $f,B\colon\D\to\C$ by
\[
 f(\zeta)=(\varphi_j'(\zeta))^{p/\kappa}F(\varphi_j(\zeta),\widehat y),
 \qquad B(z)=\Mmap((\psi'(z))^{p/\kappa}).
\]
Since $|w|<1$, the denominator $1+\bar w\zeta$ has no zeros
on a neighborhood of $\overline\D$. Thus $f$ is analytic there.
Taking the logarithms of the derivatives real at zero,
$F(z,\widehat y)=(\psi'(z))^{p/\kappa} f(\zeta)$.
Since $\Mmap(uv)=\Mmap(u)\Mmap(v)$, we have
\[
 G=G_0+Z_0,\qquad G_0=B(z)\Mmap(f(0)),\qquad
 Z_0=B(z)\big(\Mmap(f(\zeta))-\Mmap(f(0))\big).
\]
Write $u_0(\widehat y)=\Mmap(f(0))$. The function $B$ has unit norm in $L^2(\nu_p)$ since $|B(z)|^2=|\psi'(z)|^p$.

\smallskip

Put $\delta_j=1-\widetilde g_j(0)$. The maximality of $w_j$ gives
$V\widetilde g_j\le\widetilde g_j(0)$, so Lemma~\ref{centered} gives
$\delta_j\le C D_p(\widetilde g_j)=C D_p(g_j)$.
{Integrating first in $\widehat y$ gives
\[
 \int|G_0|^2\,d\eta=(1-\delta_j)|\psi'(z)|^p.
\]
Thus
\[
 \|u_0\|_{L^2(\eta)}^2=\|G_0\|_2^2=1-\delta_j\le1
\]
by the change of variables $|\psi'(z)|^p\,d\nu_p(z)=d\nu_p(\zeta)$.}

{Let $a=f(0)$,
\[
 R_f=|f|^\kappa-|a|^\kappa-\kappa\Re(\overline{\Jmap(a)}(f-a)),
\]
and $R_j=\int R_f\,d\eta$.} Then $R_j$ is the remainder in \eqref{remainder} for
$\widetilde g_j(\zeta)=\int |f(\zeta)|^\kappa\,d\eta$ and $\int R_j\,d\nu_p=\delta_j$.
By Lemma~\ref{lem:scalar-remainder}, multiplication by $|B(z)|^2$
and integration give
\begin{equation}\label{Lsize}
 \int |Z_0(z,\widehat y)|^2\,d\eta\le
 \frac2\varepsilon|\psi'(z)|^p R_j(\zeta),\qquad
 \|Z_0\|_2^2\le2\delta_j/\varepsilon.
\end{equation}
The second inequality follows by the change of variables
$|B(z)|^2d\nu_p(z)=d\nu_p(\zeta)$ and $\int R_j\,d\nu_p=\delta_j$.

\begingroup
Apply Lemma~\ref{lem:regularized} with $u=u_0$, $Z=Z_0$,
$a=a_{j,t}$, $d=d_{j,t}$ and $\chi=\chi_{j,t}=(1-a)\mathbf1_{(E'_j)^c}$,
on $L^2(\nu_p)\otimes L^2(\eta)$. {Denote the resulting operator and error by $P_{j,t}$ and $r_{j,t}$,
respectively. For each $(j,t)$, the function $\chi B$ and the number
$\|\chi Z_0\|_{L^2(\nu_p^U)}^2$ are determined by $G$ and the fixed
choices of $w_j$, independently of $\widehat y$.} Thus $P_{j,t}$ acts only on coordinate $j$ and the
operators for distinct $j$ commute. Measurability in $t$ on each
fixed vector follows from the formula \eqref{regularized-operator}
and Fubini's theorem.
\endgroup

For each $z\in\D$ we have
\begin{equation}\label{outerlength}
 \begin{aligned}
 \int_T^\infty d_{j,t}(1-a_{j,t}(z))\,dt
   &=(\lambda(X_j)-t_j)_+\\
   &\le 5(X_j-\log K_j)_+
   \le 5(X(\zeta)+\log4),
 \end{aligned}
\end{equation}
because $1\le\lambda'\le5$,
$t_j\ge\lambda(\log K_j)$ and
$X_j=X(\zeta)+\log K_j+2\log|1+\bar w\zeta|$.

\medskip
\noindent To prove \eqref{intprojectionerror}, fix $j$ and use the corresponding
$B,u_0,Z_0$.
\begingroup

By \eqref{projectionerror}, \eqref{outerlength}, \eqref{Lsize}
and the change of variables $|B(z)|^2d\nu_p(z)=d\nu_p(\zeta)$,
\[
 \int_T^\infty r_{j,t}\,dt
 \le \frac{C}{\varepsilon}
       \int_{\{\widetilde g_j\le4/\varepsilon\}}(X+1)R_j\,d\nu_p
 \le C\varepsilon^{-2}D_p(g_j).
\]
The last inequality follows from \eqref{eq:escape-new} with
$S_*=4/\varepsilon$, and $\int R_j\,d\nu_p=\delta_j\le CD_p(g_j)$.
Summation proves \eqref{intprojectionerror}.
\endgroup

\medskip
\noindent For \eqref{intprojectedenergy}, write $\log\psi'=u+iv$.
Since $B=\exp(pu/2+i pv/\kappa)$ and $p/2,p/\kappa\le1$,
\[
 |\partial_\theta B|\le \frac{2|wz|}{|1-\bar w z|}|B|
 \le 4\min\{h_z^{-1},|w|K_j\}|B|.
\]
Here $|1-\bar w z|\ge\max\{1-|z|,1-|w|\}$.
Also $h_z|\partial_\theta\zeta|=|z|h_\zeta\le h_\zeta$. Thus
\[
 h_z|\partial_\theta Z_0|\le4|Z_0|+|B|h_\zeta|\nabla\Mmap(f)(\zeta)|.
\]
This holds on almost every circle, since a nonzero $f$ has only finitely
many zeros on $\overline\D$. Squaring, changing variables and applying
\eqref{weightedgreen} in each slice gives
\[
 \|h_z\partial_\theta Z_0\|_2^2
 \le C\|Z_0\|_2^2+C\varepsilon
 \int\left(\int_\D |f|^\kappa\,d\nu_p-|f(0)|^\kappa\right)d\eta
 \le C'\delta_j/\varepsilon .
\]
Indeed the last integral equals $\delta_j$, and \eqref{Lsize} bounds
the first term.

\begingroup
Write $a=a_{j,t}$, $d_t=d_{j,t}$ and $m_t=a+d_t(1-a)$.
{By Lemma~\ref{lem:regularized},
\[
 P_{j,t}G=a(u_0B+Z_0)+d_t\xi(1-a)\mathbf1_{(E'_j)^c}B,
\]
with $\|u_0\|_{L^2(\eta)}\le1$ and $\|\xi\|_{L^2(\eta)}\le\sqrt2$.}
Since the terms multiplied by $a$ and $1-a$ have disjoint radial
supports, they are orthogonal for the quadratic form
$\mathcal E_{j,t}$. The triangle inequality for its square root gives
\begin{equation}\label{projectedenergy}
 \mathcal E_{j,t}(P_{j,t}G)\le C\left[
 \mathcal E_{j,t}(aZ_0)+\mathcal E_{j,t}(m_t B)
 +d_t\|(1-a)\mathbf1_{E'_j} B\|_2^2\right].
\end{equation}
For the last term we have used $\mathcal E_{j,t}\le\|\cdot\|_2^2$.
\endgroup

For $aZ_0$, use \eqref{radialmult} with
$\int_T^\infty e^{-t}a\,dt\le e^{-\lambda(X_j)}\le h_z$.
Together with \eqref{Lsize} and the bound for $\|h_z\partial_\theta Z_0\|_2^2$,
this bounds the integral of $\mathcal E_{j,t}(aZ_0)$ by
$C\delta_j/\varepsilon$.

For the term $m_tB$, if $j\notin J$ then $t_j=T$ and
$m_t=1$. The integer inequality $|l|\le l^2/K_j+K_j-1$ and the bound
$|\partial_\theta B|\le4|w|K_j|B|$ yield
\[
 \int_T^\infty\mathcal E_{j,t}(B)\,dt
 \le e^{-T}\mathcal D_j(B)
 \le17e^{-T}(K_j-1).
\]
For $j\in J$ put $x=\min(X_j,\log K_j)$.
Because $\lambda$ is increasing, \eqref{radialmult} applies with
\[
 v=\int_T^\infty e^{-t}m_t\,dt
 \le e^{-\lambda(x)}
 =e^{-H_0}e^{-x}(1+x)^{-4}.
\]
{The derivative bound $|\partial_\theta B|\le4e^x|B|$ therefore gives
\[
 v|\partial_\theta B|\le4e^{-H_0}(1+x)^{-4}|B|.
\]}
By the substitution $z=\varphi_j(\zeta)$ and subharmonicity of
$|\varphi_j|^2$,
\[
 \int h_z|B|^2\,d\nu_p
 =\int(1-|\varphi_j(\zeta)|^2)\,d\nu_p(\zeta)
 \le 1-|w|^2=K_j^{-1}.
\]
It follows that the integral of $|B|^2$ with respect to $\nu_p$
over $\{X_j<\tfrac12\log K_j\}$ is at most $K_j^{-1/2}$.
On its complement $(1+x)^{-8}\le2^8c_j^2$.
Since $K^{-1/2}\le C(1+\log K)^{-8}$ for $K\ge1$,
we have $\|v\partial_\theta B\|_2\le Ce^{-H_0}c_j$.
Since $\|B\|_2=1$, \eqref{radialmult} bounds the integral of
$\mathcal E_{j,t}(m_t B)$ by $Ce^{-H_0}c_j$.

By \eqref{outerlength} and the substitution $\zeta=\psi_j(z)$,
\[
 \int_T^\infty d_t\|(1-a)\mathbf1_{E'_j}B\|_2^2\,dt
 \le C\int_{\{\widetilde g_j>4/\varepsilon\}}(X+1)\,d\nu_p
 \le C\varepsilon^{-1}D_p(g_j).
\]
{The last inequality uses the second bound in
\eqref{eq:escape-new} at $S_*=4/\varepsilon$ and $\int_E g\le4\delta_j$.}
By $\delta_j\le C D_p(g_j)$ and \eqref{scarce}, the sum over $j$
of the integrals of the three terms in \eqref{projectedenergy} is
at most $C(\varepsilon^{-1}L+e^{-T}A_0+e^{-H_0})$.
Since $T=H_0+\log A_0$ and $e^{-H_0}=\varepsilon/e$,
this proves \eqref{intprojectedenergy}.

\end{proof}

The operators $P_{j,t}$ act on distinct coordinates and hence commute.
Their product permits a comparison of $\mathcal E_t(G)$ with the sum
of the one-variable energies in \eqref{intprojectedenergy}.

\begin{lemma}\label{escape-Fourier}
Let $1<p\le\kappa\le2$, $\varepsilon=p-1$, and let $F$ be an analytic
polynomial on $\D^U$ with $\int |F|^\kappa\,d\nu_p^U=1$ for the measure \eqref{bergman-measure}.
With $D_p$ as in \eqref{deficit}, put $q=|F|^\kappa$, $G=|F|^{\kappa/2-1}F$ (zero where $F=0$),
$g_j(z)=\int q(z,y')\,d\nu_p^{U\setminus\{j\}}(y')$ for $y=(y_j,y')$,
$L=\sum_jD_p(g_j)$ and $I(q)=D_p(\mathcal A q)-D_p(q)$, where
$\mathcal A q(y)=\int_\T q(\lambda y)\,d\sigma(\lambda)$.
Choose the maximizers $w_j$ of $(1-|z|^2)^pg_j(z)$ and let $A_0$
be given by Lemma~\ref{scale}. Put $T=\log(e/\varepsilon)+\log A_0$.
For $t\ge T$ let $\mathcal E_t(G)=\langle G,G-T_{e^{-t}}G\rangle_{L^2(\nu_p^U)}$,
where $T_s$ is the product Poisson operator \eqref{poisson-operator}.
Then
\[
 \frac2\kappa\int_T^\infty\mathcal E_t(G)\,dt+\log A_0
 \le2I(q)+C\log(e/\varepsilon)+C\varepsilon^{-2}L .
\]
\end{lemma}
\begin{proof}
With the same $F$ and $w_j$, take $b_{j,t},B_t$ as in
\eqref{eq:cut-masks}, and $P_{j,t},r_{j,t}$ as in Lemma~\ref{lem:integrated-contractions}.
Let $W$ be as in \eqref{maxweight}.
\begingroup
For fixed $t\ge T$, put $P_t=\prod_j P_{j,t}$. All the factors
$P_{j,t},b_{j,t}$ commute, and $0\le P_{j,t}\le b_{j,t}\le I$.
{By telescoping,
\[
 0\le B_t-P_t\le\sum_j(b_{j,t}-P_{j,t}).
\]}
Since $P_t$ is a positive contraction, $(I-P_t)^2\le I-P_t$, so
\begin{equation}\label{orthogonal-splitting}
 \|(I-P_t)G\|_2^2\le\langle(I-P_t)G,G\rangle
 \le\qmeasure\{B_t=0\}+\sum_j r_{j,t}.
\end{equation}
For each $j$, the operators $P_{i,t}$ with $i\ne j$ commute with
the multiplier
$(1-e^{-e^{-t}|k_j|})^{1/2}$ and are contractions. By \eqref{difference},
\[
 \mathcal E_t(P_tG)\le\sum_j\mathcal E_{j,t}(P_{j,t}G).
\]
{The seminorm triangle inequality and Young's inequality applied to
$G=(I-P_t)G+P_tG$, with $d=\varepsilon/10$, give}
\begin{equation}\label{joint-tail}
 \mathcal E_t(G)\le
 (1+d)\left[\qmeasure\{B_t=0\}+\sum_j r_{j,t}\right]
 +(1+d^{-1})\sum_j\mathcal E_{j,t}(P_{j,t}G).
\end{equation}
Integrating and using \eqref{intprojectionerror} and
\eqref{intprojectedenergy} gives
\begin{equation}\label{integrated-joint}
 \int_T^\infty\mathcal E_t(G)\,dt
 \le(1+d)\int_T^\infty\qmeasure\{B_t=0\}\,dt
       +C(1+\varepsilon^{-2}L).
\end{equation}
\endgroup

Put $b=1+2d$ and $C_d=32\log(32/d)$.
For $x\ge0$ the elementary inequality
$32\log(1+x)-d x\le C_d$ gives
\[
 \lambda(x)\le H_0+C_d+b x,\qquad
 \lambda(x)\le H_0+C_d+b(x-20\log(1+x))_+ .
\]
For the second inequality use $(u)_+\ge u$ and
$4+20b\le32$, so subtracting $b(x-20\log(1+x))$
from $x+4\log(1+x)$ leaves at most
$32\log(1+x)-2dx$. Thus
\[
 \{B_t=0\}\subseteq\{H_0+C_d+bW>t\}
 \qquad(t\ge T).
\]
Indeed, if $b_{j,t}=0$ on $E_j$, then $t<\lambda(X_j)$ and
$W\ge X_j$. Off $E_j$, also off $E'_j$, we have $t<t_j$, so $j\in J$ and
$t<\lambda(\log K_j)$; the second bound applies because
$W\ge(\log(K_j c_j^5))_+$.

Since $T=H_0+\log A_0$, $b\le2$ and $W\ge\tfrac12\log A_0$,
\[
 \int_T^\infty\qmeasure\{H_0+C_d+bW>t\}\,dt
 \le C_d+b\int(W-\tfrac12\log A_0)\,d\qmeasure .
\]
{{Since $0<\varepsilon\le1$,
\[
 (1+d)b=1+3\varepsilon/10+\varepsilon^2/50\le1+\varepsilon\le\kappa.
\]}}
Multiply \eqref{integrated-joint} by $2/\kappa$ and add $\log A_0$.
Since $W-\tfrac12\log A_0\ge0$,
$2(1+d)b/\kappa\le2$ and $C_d\le C\log(e/\varepsilon)$, we obtain
\[
 \frac2\kappa\int_T^\infty\mathcal E_t(G)\,dt+\log A_0
 \le 2\int W\,d\qmeasure+C\log(e/\varepsilon)+C\varepsilon^{-2}L .
\]
By Lemma~\ref{escapeKL},
\[
 \frac2\kappa\int_T^\infty\mathcal E_t(G)\,dt+\log A_0
 \le 2I(q)+C\log(e/\varepsilon)+C\varepsilon^{-2}L.
\]
\end{proof}
\endgroup
\endgroup

The energy of $\Mmap(F)$ controls the pairing of the increments of
$F$ and $\Jmap(F)$ with the same factor $2/\kappa$ as in
Lemma~\ref{escape-Fourier}.

\begin{lemma}\label{lem:scalar-pairing}
Let $1<\kappa\le2$ and let $\Jmap,\Mmap$ be the maps defined before \eqref{maps}.
For $u,w\in\C$ and $\beta=2/\kappa$,
\begin{equation}\label{numradius}
 0\le\Re\big[(\overline{\Jmap(u)}-\overline{\Jmap(w)})(u-w)\big]
 \le\beta|\Mmap(u)-\Mmap(w)|^2 \qquad(u,w\in\C).
\end{equation}
\end{lemma}
\begin{proof}
The lower bound follows from convexity of $|u|^\kappa$.
For $uw\ne0$ put $x=|u|^{\kappa/2}$, $y=|w|^{\kappa/2}$ and
$\theta=\arg u-\arg w$. By the arithmetic-geometric mean inequality
and the refined Heinz inequality \cite[(2.2)]{KM} at weight $1/\kappa$,
\[
 0\le S:=|u||w|^{\kappa-1}+|w||u|^{\kappa-1}-2xy
 \le(2/\kappa-1)(x-y)^2 .
\]
The real part in \eqref{numradius} equals
$|\Mmap(u)-\Mmap(w)|^2-S\cos\theta$. Since
$|x-y|\le|\Mmap(u)-\Mmap(w)|$, the upper bound follows.
The case $uw=0$ follows by continuity.
\end{proof}

\Needspace{12\baselineskip}
\begin{lemma}\label{mult}
Let $1\le p_0<2$, $1<p\le2/p_0$, $\kappa=p_0p$ and $\varepsilon=p-1$.
Let $U$ be a finite set and $F$ an analytic polynomial on $\D^U$
with $\int|F|^\kappa\,d\nu_p^U=1$, where $\nu_p$ is given by
\eqref{bergman-measure}.
For any finite set $E\supseteq U$, define $\mathcal L_U$ on polynomials
in the variables indexed by $E$ by
\[
 \mathcal L_U z^\alpha=\log\left(1+\sum_{j\in U}\alpha_j\right)z^\alpha .
\]
Write $q=|F|^\kappa$ and $g_j(z)=\int q(z,y')\,d\nu_p^{U\setminus\{j\}}(y')$,
where $y=(y_j,y')$.
With $D_p$ as in \eqref{deficit} and $\mathcal A q(y)=\int_\T q(\lambda y)\,d\sigma(\lambda)$, put
$I(q)=D_p(\mathcal A q)-D_p(q)$ and $L=\sum_{j\in U}D_p(g_j)$. Then
\[
 \Re\int|F|^{\kappa-2}\bar F\,\mathcal L_U F\,d\nu_p^U
 \le 2I(q)+C\log(e/\varepsilon)
                         +C{\varepsilon^{-2}} L ,
\]
with the integrand taken to be zero when $F=0$.
\end{lemma}
\begin{proof}
Put $\beta=2/\kappa$.

Let $s>0$ and $y'=\zeta y$ as in \eqref{paired}.
Then $\int\overline{\Jmap(F(y))}F(y')\,d\rho_s=\mathcal B_s$.
Interchanging $y$ and $y'$ and using $\int|F|^\kappa\,d\nu_p^U=1$ gives
\[
 \begin{aligned}
 2(1-\Re\mathcal B_s)
 &=\Re\int\big(\overline{\Jmap(F(y))}-\overline{\Jmap(F(y'))}\big)
       \big(F(y)-F(y')\big)\,d\rho_s\\
 &\le\beta\int|G(y)-G(y')|^2\,d\rho_s\\
 &=2\beta\big(\|G\|_2^2-\langle G,T_sG\rangle\big),
 \end{aligned}
\]
where $G=\Mmap(F)$ and the inequality is \eqref{numradius}.

Frullani's formula \cite[(5.8.8)]{BorMoll} gives
\[
 \log(1+x)=\int_0^\infty e^{-s}(1-e^{-sx})\,\frac{ds}{s},
 \qquad x\ge0.
\]
Applying it to each monomial, we obtain
\[
 \mathcal L_U F=\int_0^\infty e^{-s}(F-T_sF)\,\frac{ds}{s}.
\]
Since $\int\overline{\Jmap(F)}F\,d\nu_p^U=1$, we get
\[
 \Re\int\overline{\Jmap(F)}\,\mathcal L_U F\,d\nu_p^U
 =\int_0^\infty e^{-s}(1-\Re \mathcal B_s)\,\frac{ds}{s}.
\]
Choose and fix the maximizers $w_j$ as above, and take $A_0$ as in
Lemma~\ref{scale}. Put $H_0=\log(e/\varepsilon)$, $T=H_0+\log A_0$
and $a=e^{-T}$.
For $0<s<a$, \eqref{numradius} gives
$1-\Re\mathcal B_s\le(2/\kappa)\mathcal E_{-\log s}(G)$.
Lemma~\ref{escape-Fourier} therefore gives
\[
 \begin{aligned}
 \int_0^a e^{-s}(1-\Re\mathcal B_s)\,\frac{ds}{s}
 &\le\frac2\kappa\int_T^\infty\mathcal E_t(G)\,dt\\
 &\le 2I(q)-\log A_0+C\log(e/\varepsilon)+C{\varepsilon^{-2}}L .
 \end{aligned}
\]
By Lemma~\ref{correlation} for these same choices of $w_j$ and
$|\mathcal B_s|\le1$,
\[
 \int_a^\infty e^{-s}(1-\Re\mathcal B_s)\,\frac{ds}{s}
 \le T+\int_a^{1/A_0}\frac{ds}{s}
 +\int_{1/A_0}^1|\mathcal B_s|\frac{ds}{s}+2/e
 \le\log A_0+2H_0+C(1+L).
\]
Here $\int_a^{1/A_0}ds/s=T-\log A_0=H_0$. Adding the two estimates gives
\[
 \Re\int\overline{\Jmap(F)}\,\mathcal L_U F\,d\nu_p^U
 \le 2I(q)+C\big(\log(e/\varepsilon)+\varepsilon^{-2}L+H_0+1+L\big).
\]
As $H_0=\log(e/\varepsilon)\ge1$ and $\varepsilon\le1$, this proves the lemma.
\end{proof}

The marginal deficits in Lemma~\ref{mult} depend on the choice of $U$.
To offset the factor $\varepsilon^{-2}$, we need a bound for their
expected sum proportional to $\pi_p=c_0\varepsilon^2$.

\begin{lemma}\label{disjoint}
Let $E$ be finite and $h\colon 2^E\to\mathbb R$. For $j\notin S$ put
$\Delta_j(S)=h(S\cup\{j\})-h(S)$. Suppose
\[
 \Delta_j(B)\ge\Delta_j(S)\ge0
 \qquad(B\subseteq S\subseteq E\setminus\{j\}).
\]
Let $U$ be a random subset of $E$ obtained by including each
element independently with probability $0<\pi<1/2$. Then
\[
 (1-2\pi)\,\mathbb E\sum_{j\in U}\Delta_j(E\setminus U)
 \le \pi\big(h(E)-\mathbb E h(U)\big).
\]
\end{lemma}
\begin{proof}
For $0\le t\le1$, let $U_t$ contain each index independently with
probability $t$ and set $H(t)=\mathbb E h(U_t)$.
Differentiating the finite sum defining this expectation gives
\[
 H'(t)=\sum_{j\in E}\mathbb E\Delta_j(U_t\setminus\{j\}).
\]
The hypothesis on $\Delta_j$ implies that $H'$ is nonnegative and
nonincreasing (see also \cite[Section~2]{CVZ}, on multilinear extensions
of submodular functions). Conditioning on $j\in U$ gives
\[
 \mathbb E\sum_{j\in U}\Delta_j(E\setminus U)
 =\pi H'(1-\pi)
 \le \frac{\pi}{1-2\pi}\big(H(1-\pi)-H(\pi)\big)
 \le \frac{\pi}{1-2\pi}\big(h(E)-\mathbb E h(U)\big).\qedhere
\]
\end{proof}

\Needspace{13\baselineskip}
For the marginal density $f_S$ of $f$ on the coordinates in $S$,
the increments of $S\mapsto D_p(f_S)$ are averages of one-variable
deficits. Concavity of $D_p$ makes these increments decreasing.

\begin{lemma}\label{avglemma}
There is an absolute $0<c_0\le1/4$ with the following property.
Let $1\le p_0<2$, $1<p\le a_*=2/p_0$, $\kappa=p_0p$ and
$\varepsilon=p-1$. Let $E=\{1,\ldots,n\}$ and $Q$ be a nonzero
$m$-homogeneous polynomial in the variables indexed by $E$.
With $\nu_p$ and $D_p$ given by \eqref{bergman-measure} and
\eqref{deficit}, put $Z_Q=\int |Q|^\kappa\,d\nu_p^E$, $f=|Q|^\kappa/Z_Q$ and
$\Jmap(u)=|u|^{\kappa-2}u$ with $\Jmap(0)=0$.
Define $\mathcal L_p$ on monomials by
$\mathcal L_p z^\alpha=\ell_p(\alpha)z^\alpha$, where
$\ell_p$ is given by \eqref{weights} with $\pi_p=c_0\varepsilon^2$.
Then
\[
 \frac1{Z_Q}\Re\int\overline{\Jmap(Q)}\,\mathcal L_p Q\,d\nu_p^E
 \le 2D_p(f)+C\log(e/\varepsilon).
\]
\end{lemma}

\begin{proof}
For $S\subseteq E$ put $U=E\setminus S$ and write
$z=(x,y)\in\D^S\times\D^U$. Define $f_S\colon\D^S\to[0,\infty)$ and
the measure $\mu_S$ on $\D^S$ by
\[
 f_S(x)=\int_{\D^U}f(x,y)\,d\nu_p^U(y),\qquad d\mu_S(x)=f_S(x)\,d\nu_p^S(x).
\]
For $f_S(x)>0$ define $F_x\colon\D^U\to\C$ and $q_x\colon\D^U\to[0,\infty)$ by
\[
 F_x(y)=\frac{Q(x,y)}{(Z_Q f_S(x))^{1/\kappa}},\qquad
 q_x(y)=|F_x(y)|^\kappa=\frac{f(x,y)}{f_S(x)} .
\]
If $f_S(x)=0$, set $F_x=q_x=1$. In either case
$q_x=|F_x|^\kappa$ and $\int_{\D^U}q_x\,d\nu_p^U=1$.
For $j\in U$ write $y=(z_j,y')$ and define $g_{j,x}\colon\D\to[0,\infty)$ by
\[
 g_{j,x}(z_j)=\int_{\D^{U\setminus\{j\}}}q_x(z_j,y')\,d\nu_p^{U\setminus\{j\}}(y').
\]
Then $\int_\D g_{j,x}\,d\nu_p=1$. Also $f_\varnothing=1$ and $f_E=f$.

{The functions $F_x$ have $L^\kappa(\nu_p^U)$-norm one and belong
to the finite-dimensional space of polynomials of degree at most $m$.
By equivalence of norms, $\sup_{y\in\D^U}|F_x(y)|$ is bounded
independently of $x$ for fixed $p,m,n$.} Thus $q_x$, its marginals and its rotation average are uniformly
bounded, and $\int X\,d\nu_p=1/\varepsilon$ ensures integrability in
\eqref{deficit}.

Define $h\colon 2^E\to[0,\infty)$ by $h(S)=D_p(f_S)$.
The inequality $h(S)\ge0$ follows from Lemma~\ref{local}
with $F=Q/Z_Q^{1/\kappa}$ and $d\eta=d\nu_p^U$.

{By homogeneity, $f(x,\lambda y)=f(\bar\lambda x,y)$ for $\lambda\in\T$.
Integrating first in $x$ and then in $\lambda$, and using rotation invariance, gives
\[
 \int\mathcal A q_x\,d\mu_S(x)=f_U.
\]}
Since $D_p(q_x)\ge0$, concavity yields
\[
 \int I(q_x)\,d\mu_S(x)\le\int D_p(\mathcal A q_x)\,d\mu_S(x)
 \le D_p(f_U)=h(U).
\]

For $j\notin S$ the conditional density of $z_j$ given $x$ is
$g_{j,x}$. By \eqref{conditional}, now grouping the coordinates in $S$,
\[
 \Delta_j(S)=h(S\cup\{j\})-h(S)=\int D_p(g_{j,x})\,d\mu_S(x)\ge0 .
\]
For $B\subseteq S$, write $x=(u,v)$ with $u\in\D^B$ and
$v\in\D^{S\setminus B}$. For $f_B(u)>0$, the conditional density
of $z_j$ given $u$ is the average of $g_{j,(u,v)}$ with respect to the
probability measure
$f_S(u,v)\,d\nu_p^{S\setminus B}(v)/f_B(u)$.
Concavity of $D_p$ therefore gives $\Delta_j(B)\ge\Delta_j(S)$.

For fixed $U=E\setminus S$, the operator $\mathcal L_U$ acts only
on the $y$ variables. Apply Lemma~\ref{mult} to $F_x$ and integrate
against $\mu_S$. {For $f_S(x)>0$, homogeneity of $\Jmap$ and linearity of $\mathcal L_U$
give
\[
 \overline{\Jmap(F_x)}\,\mathcal L_U F_x
 =\frac{\overline{\Jmap(Q(x,\cdot))}\,\mathcal L_U Q(x,\cdot)}
       {Z_Q f_S(x)}.
\]
Multiplication by $f_S(x)$ leaves the factor $1/Z_Q$.}
When $f_S(x)=0$, $Q(x,\cdot)$ vanishes identically. Thus
\[
 \frac1{Z_Q}\Re\int\overline{\Jmap(Q)}\,\mathcal L_U Q\,d\nu_p^E
 \le 2h(U)+A{\varepsilon^{-2}}\sum_{j\in U}\Delta_j(S)
       +C\log(e/\varepsilon),
\]
where $A>0$ is absolute.

Take $c_0=\min\{1/4,1/A\}$ and include each index independently in
$U$ with probability $\pi_p=c_0{\varepsilon^2}$. By \eqref{weights},
$\mathbb E\mathcal L_U=\mathcal L_p$ on each monomial. Lemma~\ref{disjoint}
and $1-2\pi_p\ge1/2$ give
\[
 A{\varepsilon^{-2}}\mathbb E\sum_{j\in U}\Delta_j(E\setminus U)
 \le 2Ac_0\big(h(E)-\mathbb E h(U)\big)
 \le 2\big(h(E)-\mathbb E h(U)\big).
\]
Taking expectations in the estimate for $\mathcal L_U$ gives
\[
 \frac1{Z_Q}\Re\int\overline{\Jmap(Q)}\,\mathcal L_p Q\,d\nu_p^E
 \le 2h(E)+C\log(e/\varepsilon)
 =2D_p(f)+C\log(e/\varepsilon).
\]
\end{proof}

\begin{proof}[Proof of Lemma~\ref{path}]
Fix $c_0$ as in Lemma~\ref{avglemma}. It suffices to consider $P\ne0$.
Let $a_*=2/p_0$, $E=\{1,\ldots,n\}$ and, for $1<p\le a_*$,
put $\varepsilon=p-1$, $\kappa=p_0p$.
Write $\Jmap(u)=|u|^{\kappa-2}u$ with $\Jmap(0)=0$ and
$\mathcal L_p z^\alpha=\ell_p(\alpha)z^\alpha$ as in Lemma~\ref{avglemma}.
By Lemma~\ref{avglemma},
\[
 \frac{\Re\int\overline{\Jmap(Q)}\,\mathcal L_p Q\,d\nu_p^E}{Z_Q}
 \le 2D_p(|Q|^\kappa/Z_Q)+C\log(e/\varepsilon),
 \qquad Z_Q=\int|Q|^\kappa\,d\nu_p^E,
\]
for nonzero $m$-homogeneous $Q$.
As in Gross's proof of hypercontractivity from a logarithmic Sobolev
inequality \cite{Gross}, we differentiate a norm whose exponent varies.
Here the measure $\nu_p^E$ also varies with $p$, and its derivative
contributes to the deficit $D_p$.
For $1\le p\le a_*$ define
\[
 Q_p(z)=\sum_{|\alpha|=m}c_\alpha
   \exp\left(\int_1^p\ell_u(\alpha)\,\frac{du}{2p_0u^2}\right)z^\alpha.
\]

Then $Q_1=P$. For $1<p<a_*$, differentiation of each coefficient gives
\[
 Q'_p(z)=\sum_{|\alpha|=m}\frac{\ell_p(\alpha)}{2p_0p^2}\,c_\alpha
 \exp\left(\int_1^p\ell_u(\alpha)\frac{du}{2p_0u^2}\right)z^\alpha
 =\frac{\mathcal L_pQ_p(z)}{2p_0p^2}.
\]
For $1<p\le a_*$ set
\[
 Z(p)=\int |Q_p|^{p_0p}\,d\nu_p^E,\qquad f=|Q_p|^{p_0p}/Z(p).
\]

Write $dA^E$ for normalized product area measure on $\D^E$.
Since $d\nu_p^E=(p-1)^n\prod_{j\in E}(1-|z_j|^2)^{p-2}\,dA^E$,
for $1<p<a_*$ we have
\[
\begin{aligned}
\frac{d}{dp}|Q_p(z)|^\kappa
&=p_0|Q_p(z)|^\kappa\log |Q_p(z)|+
\kappa\Re\big(\overline{\Jmap(Q_p(z))}Q'_p(z)\big),\\
\frac{d}{dp}\log\frac{d\nu_p^E}{dA^E}(z)
&=\frac{n}{p-1}+\sum_{j\in E}\log(1-|z_j|^2).
\end{aligned}
\]
We take $|Q_p(z)|^\kappa\log |Q_p(z)|=0$ at a zero of $Q_p$.
Both sides of the first identity vanish there, since
$Q_{p+h}(z)=O(|h|)$ and $p_0p>1$.
To justify differentiation under the integral, fix an interval
$[b_1,b_2]\subset(1,a_*]$. The coefficients of $Q_p$ and their
derivatives are bounded there, and $u^\kappa\log u$ and $u^{\kappa-1}$
tend to zero uniformly in $p$ as $u\downarrow0$. The derivative of
$|Q_p|^\kappa\,d\nu_p^E/dA^E$ is therefore bounded in modulus by
a constant times
\[
 \left(1+\sum_{j\in E}X_j\right)\frac{d\nu_{b_1}^E}{dA^E}.
\]
{Since $X_j=-\log(1-|z_j|^2)$ and
\[
 \int X_j\,d\nu_{b_1}^E=1/(b_1-1),
\]
this bound is integrable.}

Using $p\kappa/(2p_0p^2)=1/2$ and $\log V_E=p\sum_j\log(1-|z_j|^2)$,
we obtain
\[
\begin{aligned}
 \frac{pZ'}{Z}
 &=\int f\log |Q_p|^\kappa\,d\nu_p^E+
   \int f\left(\frac{pn}{p-1}+\log V_E\right)d\nu_p^E\\
 &\quad+\frac{1}{2Z}\Re\int\overline{\Jmap(Q_p)}\,\mathcal L_p Q_p\,d\nu_p^E .
\end{aligned}
\]
Since $\log |Q_p|^\kappa=\log f+\log Z$ wherever $f>0$,
Lemma~\ref{avglemma} yields
\[
\begin{aligned}
 p_0p^2\frac{d}{dp}\left(\frac{\log Z}{p_0p}\right)
 &=\frac{pZ'}Z-\log Z\\
 &=-D_p(f)+\frac{1}{2Z}\Re\int\overline{\Jmap(Q_p)}\,
                                      \mathcal L_p Q_p\,d\nu_p^E\\
 &\le -D_p(f)+\tfrac12\big(2D_p(f)+C\log(e/\varepsilon)\big)
 \le C\log\frac e{p-1}.
\end{aligned}
\]
Writing $\omega=a_*-1$ and integrating from $b$ to $a_*$, where $1<b<a_*$, we obtain
\[
 \tfrac12\log Z(a_*)-\tfrac1{p_0b}\log Z(b)
 \le C\int_b^{a_*}\frac{1}{p_0p^2}\log\frac e{p-1}\,dp
 \le C\omega\log(e^2/\omega).
\]
{The last inequality uses $p_0p^2\ge1$ and
\[
 \int_0^\omega\log(e/u)\,du=\omega\log(e^2/\omega).
\]}

For $1<b<a_*$ write $z_j=r_j\zeta_j$ and substitute
$u_j=(1-r_j^2)^{b-1}$. Since $du_j=-2(b-1)r_j(1-r_j^2)^{b-2}\,dr_j$,
\[
 Z(b)=\int_{(0,1)^n}\int_{\T^n}
 \left|Q_b\left(\left(\sqrt{1-u_j^{1/(b-1)}}\,\zeta_j\right)_{j=1}^n\right)\right|^{p_0b}
 \,d\sigma(\zeta)\,du .
\]
For $0<u_j<1$, each $\sqrt{1-u_j^{1/(b-1)}}$ tends to one as
$b\downarrow1$. Since the coefficients of $Q_b$ converge to those of $P$
and their number is finite,
{the integrand is uniformly bounded. By dominated convergence,
\[
 Z(b)\to\int_{\T^n}|P|^{p_0}\,d\sigma=\|P\|_{p_0}^{p_0}.
\]

At $p=a_*$ we have $\kappa=2$. Euler's beta integral \cite[(5.12.1)]{NIST} gives}
\[
 \int_\D |z|^{2k}\,d\nu_{a_*}(z)
 =(a_*-1)B(k+1,a_*-1)=1/b_{a_*}(k).
\]
Distinct monomials are orthogonal in $L^2(\nu_{a_*}^E)$ by rotation
invariance in each variable. By \eqref{weights}, the coefficient of
$z^\alpha$ in $Q_{a_*}$ is $c_\alpha W_\alpha^{1/2}$. Hence
\[
 Z(a_*)=\sum_{|\alpha|=m}W_\alpha|c_\alpha|^2
       \prod_{j=1}^n\frac1{b_{a_*}(\alpha_j)}
 =\sum_{|\alpha|=m}W_\alpha\frac{|c_\alpha|^2}{d_{a_*}(\alpha)}.
\]
Letting $b\downarrow1$ in the bound for $\log Z(a_*)$ gives
\[
 Z(a_*)\le\exp\big(C\omega\log(e^2/\omega)\big)\|P\|_{p_0}^2
 \le C'\|P\|_{p_0}^2,
\]
since $\omega\log(e^2/\omega)\le2$ for $0<\omega\le1$.
\end{proof}

\Needspace{13\baselineskip}
\section{Proof of Theorem~\ref{main}}\label{final-proof}
Lemmas~\ref{large} and~\ref{small} give the upper estimate.
For the lower estimate we use powers of the sum of the coordinate
functions.

\begin{lemma}\label{lem:integer-moments}
Let $S_n(z)=z_1+\cdots+z_n$. For integers $j\ge1$ and $n\ge j$,
\begin{equation}\label{integer-moments}
 (j!)^2\binom nj\le \|S_n\|_{2j}^{2j}\le j!\,n^j .
\end{equation}
In particular, for each fixed $j$,
\begin{equation}\label{moment-limit}
 \lim_{n\to\infty}n^{-j}\|S_n\|_{2j}^{2j}=j!.
\end{equation}
\end{lemma}
\begin{proof}
For every integer $j\ge1$, the coefficients of $S_n^j$
are nonnegative, their sum is $n^j$, and each is at most $j!$.
The coefficient of each product of $j$ distinct variables is $j!$.
By Parseval's identity, for $n\ge j$,
\[
 (j!)^2\binom nj\le \|S_n\|_{2j}^{2j}
 =\sum_{|\alpha|=j}\binom j\alpha^2
 \le j!\sum_{|\alpha|=j}\binom j\alpha=j!\,n^j,
\]
where $\binom j\alpha=j!/(\alpha_1!\cdots\alpha_n!)$.
Dividing by $n^j$ and letting $n\to\infty$ gives \eqref{moment-limit}.
\end{proof}

\begin{lemma}\label{lem:uniform-stirling}
For $x>0$ write Stirling's formula in the form
\[
 \Gamma(1+x)=\sqrt{2\pi x}(x/e)^x e^{r(x)},
 \qquad 0<r(x)<1/(12x).
\]
Uniformly for integers $m\ge1$ and real $u\ge1$,
\begin{equation}\label{uniform-stirling}
 \Gamma(1+mu/2)^{1/u}
 \asymp\left(\frac{mu}{2e}\right)^{m/2}m^{1/(2u)}.
\end{equation}
For integers $j\ge1$,
\[
 (j+\tfrac12)\log j-j\le\log(j!)
 \le (j+\tfrac12)\log j-j+4.
\]
\end{lemma}
\begin{proof}
Stirling's formula \cite[Sections~5.11(i)--(ii)]{NIST} gives
\[
 \Gamma(1+mu/2)^{1/u}
 =\left(\frac{mu}{2e}\right)^{m/2}(\pi mu)^{1/(2u)}e^{r(mu/2)/u}.
\]
The bound follows because $\log(\pi u)/u$ is bounded and
$0<r(mu/2)/u\le1/(6mu^2)$. Taking logarithms of Stirling's formula
at $x=j$ gives the factorial estimates.
\end{proof}

The least even integer greater than or equal to $mp_0$ is
$2\lceil m/a_*\rceil$, where $a_*=2/p_0$.

\begin{lemma}\label{lem:rounded-factorial}
Let $m\ge1$ be an integer, $1\le a_*\le2$, and put
$\omega=a_*-1$, $h=\lceil m/a_*\rceil$ and $b=m/h$. Then
\begin{equation}\label{rounded-factorial}
 \frac{m!}{a_*^m(h!)^b}\ge e^{-10}m^{-\omega/2}.
\end{equation}
\end{lemma}
\begin{proof}
Since $1\le b\le a_*\le2$ and $bh=m$, the factorial estimates of
Lemma~\ref{lem:uniform-stirling} give
\[
 \log\frac{m!}{b^m(h!)^b}
 \ge -\frac{b-1}{2}\log m+\frac b2\log b-4b
 \ge -\frac{\omega}{2}\log m-8.
\]
Moreover,
\[
 m\log(a_*/b)\le m(a_*/b-1)=a_*h-m<a_*\le2.
\]
Consequently,
\[
 \frac{m!}{a_*^m(h!)^b}\ge e^{-10}m^{-\omega/2}.
\]
\end{proof}

\begin{proof}[Proof of Theorem~\ref{main}]
Put $a_*=2/p_0$ and $\omega=a_*-1$.
For $p_0=2$ the assertion follows from Parseval's identity.
{For $1\le p_0<2$, adding the estimates of Lemmas~\ref{large}
and~\ref{small} and taking square roots gives
\[
 K_m(p_0)\le C m^{-\omega/4}.
\]}

For the reverse inequality, take the powers of linear forms used in the proof of
\cite[Lemma~2.1]{DM}: $S_n(z)=z_1+\cdots+z_n$ and $P_n=S_n^m$.

Set $h=\lceil m/a_*\rceil$ and $b=m/h$. Then $1\le b\le a_*\le2$.
Since $mp_0\le2h$ and $\sigma$ is a probability measure,
Lemma~\ref{lem:integer-moments} gives
\begin{equation}\label{rounded-moment}
 \|P_n\|_{p_0}^2=\|S_n\|_{mp_0}^{2m}
 \le\|S_n\|_{2h}^{2m}\le (h!)^b n^m,\qquad n\ge m.
\end{equation}
For each monomial involving $m$ distinct variables,
$d_{a_*}(\alpha)=a_*^m$.
Restricting the coefficient sum to these terms, we obtain
\[
 \frac{(m!)^2}{a_*^m}\binom nm
 \le K_m(p_0)^2\|P_n\|_{p_0}^2
 \le K_m(p_0)^2(h!)^b n^m.
\]
{Dividing by $n^m$ and letting $n$ tend to infinity gives}
\begin{equation}\label{rounded-lower}
 K_m(p_0)^2\ge\frac{m!}{a_*^m(h!)^b}.
\end{equation}

Taking square roots in \eqref{rounded-lower} and using
Lemma~\ref{lem:rounded-factorial}, we obtain
\[
 K_m(p_0)\ge e^{-5}m^{-\omega/4}.\qedhere
\]
\end{proof}

In estimating the coefficient sum we discarded the monomials of
$S_n^m$ in which some variable occurs more than once. Kwapie\'n's
construction discards these monomials before taking the $L^{p_0}$ norm
as well.

\begin{proposition}\label{prop:gaussian-lower}
For every integer $m\ge1$ and $1\le p_0<2$, with $a_*=2/p_0$,
\[
 K_m(p_0)\ge a_*^{-m/2}
 \frac{\Gamma(1+m)^{1/2}}{\Gamma(1+m/a_*)^{a_*/2}}.
\]
For each fixed $p_0$ in this range,
\[
 \liminf_{m\to\infty}m^{(2/p_0-1)/4}K_m(p_0)
 \ge\left(\frac2{p_0}\right)^{1/(2p_0)}
 (2\pi)^{-(2/p_0-1)/4}.
\]
\end{proposition}
\begin{proof}
Use the polynomials in Kwapie\'n's construction
\cite[Proposition~2.1 and Lemma~2.1]{DM}:
\[
 Q_n(z)=m!\,n^{-m/2}
 \sum_{1\le j_1<\cdots<j_m\le n}z_{j_1}\cdots z_{j_m}.
\]
{For fixed $m$,
\[
 \|Q_n\|_2^2=(m!)^2n^{-m}\binom nm\to m!,
\]
and Defant and Masty\l o \cite[Lemma~2.1]{DM} give
\[
 \|Q_n\|_{p_0}\to\Gamma(1+mp_0/2)^{1/p_0}.
\]}
Since every monomial of $Q_n$ has weight $a_*^m$, where $a_*=2/p_0$,
\[
 K_m(p_0)\ge a_*^{-m/2}
 \frac{\Gamma(1+m)^{1/2}}{\Gamma(1+m/a_*)^{a_*/2}}.
\]
By Stirling's formula,
\[
 \liminf_{m\to\infty}m^{(2/p_0-1)/4}K_m(p_0)
 \ge\left(\frac2{p_0}\right)^{1/(2p_0)}
 (2\pi)^{-(2/p_0-1)/4}.
\]
\end{proof}

\section{Proofs of the corollaries}\label{sec:even}

\begin{lemma}\label{lem:homogenization}
Let $m\ge1$ and let $P$ be a polynomial of total degree at most $m$.
Its homogenization $Q$ of degree $m$ satisfies $\|Q\|_r=\|P\|_r$
for every $r>0$. In particular, for $0<p\le q<\infty$, the optimal
constant over polynomials of total degree at most $m$ in arbitrary
dimension equals $B_m(p,q)$.
\end{lemma}
\begin{proof}
For $P(z)=\sum_{|\alpha|\le m}c_\alpha z^\alpha$, homogenize as in
\cite[proof of Theorem~2.1(i)]{DM} by setting
\[
 Q(z,w)=\sum_{|\alpha|\le m}c_\alpha z^\alpha w^{m-|\alpha|}.
\]
Then $Q$ is $m$-homogeneous and, for $w\in\T$,
$Q(z,w)=w^mP(\bar w z)$. Thus for every $r>0$,
\[
 \|Q\|_r^r
 =\int_\T\int_{\T^n}|P(\bar w z)|^r\,d\sigma(z)\,d\sigma(w)
 =\int_\T\|P\|_r^r\,d\sigma(w)=\|P\|_r^r.
\]
Since homogenization preserves every $L^r$-norm, the optimal
constant over polynomials of total degree at most $m$ equals
$B_m(p,q)$ for every $0<p\le q<\infty$.
\end{proof}

\begin{proof}[Proof of Corollary~\ref{helson}]
{Theorem~\ref{main} with $p_0=1$ gives the result, since $H_m=K_m(1)$.}
\end{proof}

\begin{proof}[Proof of Corollary~\ref{bayart}]
Put $a_*=2/p_0$ and $\omega=a_*-1$. Each factor $1+\omega/\ell$
in $b_{a_*}(k)$ is at most $a_*$. {Hence
\[
 d_{a_*}(\alpha)\le\prod_j a_*^{\alpha_j}=a_*^m
\]
when $|\alpha|=m$. Thus every $m$-homogeneous polynomial $P$ satisfies}
\[
 a_*^{-m/2}\|P\|_2
 \le\left(\sum_{|\alpha|=m}\frac{|c_\alpha|^2}{d_{a_*}(\alpha)}\right)^{1/2}
 \le K_m(p_0)\|P\|_{p_0}.
\]
By Theorem~\ref{main},
\[
 B_m(p_0,2)\le a_*^{m/2}K_m(p_0)
 \le C a_*^{m/2}m^{-\omega/4}.
\]
For the reverse inequality take $P_n=S_n^m$, $h=\lceil m/a_*\rceil$
and $b=m/h$ as in the proof of Theorem~\ref{main}.
By \eqref{moment-limit}, \eqref{rounded-moment} and \eqref{rounded-factorial},
\[
 B_m(p_0,2)^2\ge
 \lim_{n\to\infty}\frac{\|S_n\|_{2m}^{2m}}{(h!)^b n^m}
 =\frac{m!}{(h!)^b}\ge e^{-10}a_*^m m^{-\omega/2}.\qedhere
\]
\end{proof}

For $q=2k$ the identity $\|P\|_{2k}^k=\|P^k\|_2$ reduces the upper
estimate to counting the terms in each coefficient of $P^k$.

\begin{lemma}\label{lem:even-convolution}
For positive integers $m,k$,
\begin{equation}\label{even-exact-two}
 B_m(2,2k)=\left(\frac{(km)!}{(m!)^k}\right)^{1/(2k)}.
\end{equation}
\end{lemma}
\begin{proof}
We use the convolution argument of \cite[Section~5]{DP}
for $p=2$ and $q=4$, with $k$ factors in place of two.
Let $P(z)=\sum_{|\alpha|=m}c_\alpha z^\alpha$. For $|\gamma|=km$ let
$\mathcal D_\gamma$ be the set of ordered $k$-tuples
$(\alpha^{(1)},\ldots,\alpha^{(k)})$ with
$|\alpha^{(i)}|=m$ and $\sum_i\alpha^{(i)}=\gamma$. The coefficient of
$z^\gamma$ in $P^k$ is
\[
 C_\gamma=\sum_{(\alpha^{(1)},\ldots,\alpha^{(k)})\in\mathcal D_\gamma}
 \prod_{i=1}^k c_{\alpha^{(i)}}.
\]
To bound $|\mathcal D_\gamma|$, take $km$ labeled objects, with
$\gamma_j$ of them of type $j$. Every ordered partition into $k$ blocks
of size $m$ determines a member of $\mathcal D_\gamma$ by counting the
objects of each type in each block. Conversely, each member of
$\mathcal D_\gamma$ is obtained from at least one such partition.
It follows that
\[
 |\mathcal D_\gamma|\le\frac{(km)!}{(m!)^k}.
\]
By Parseval's identity and Cauchy--Schwarz,
\[
 \begin{aligned}
 \|P\|_{2k}^{2k}=\|P^k\|_2^2
 &=\sum_{|\gamma|=km}|C_\gamma|^2\\
 &\le\frac{(km)!}{(m!)^k}
 \sum_{|\gamma|=km}\sum_{\mathcal D_\gamma}
 \prod_{i=1}^k|c_{\alpha^{(i)}}|^2\\
 &=\frac{(km)!}{(m!)^k}
 \left(\sum_{|\alpha|=m}|c_\alpha|^2\right)^k.
 \end{aligned}
\]
The last equality holds because each ordered $k$-tuple occurs
exactly once, for $\gamma=\alpha^{(1)}+\cdots+\alpha^{(k)}$.
Taking $2k$th roots gives
\begin{equation}\label{even-convolution}
 \|P\|_{2k}\le\frac{\Gamma(1+km)^{1/(2k)}}{\Gamma(1+m)^{1/2}}
 \|P\|_2.
\end{equation}

For the reverse inequality take $P_n=S_n^m$. By \eqref{moment-limit}
with $j=km$ and $j=m$,
\[
 \lim_{n\to\infty}\frac{\|P_n\|_{2k}}{\|P_n\|_2}
 =\frac{((km)!)^{1/(2k)}}{(m!)^{1/2}}.
\]
Together with \eqref{even-convolution}, this gives \eqref{even-exact-two}.
\end{proof}

\begin{proof}[Proof of Corollary~\ref{even-exponents}]
For (i), by Corollary~\ref{bayart} and \eqref{uniform-stirling},
\[
 B_m(p_0,2)\le C\frac{\Gamma(1+m)^{1/2}}
{\Gamma(1+mp_0/2)^{1/p_0}}.
\]
For $P\ne0$, \eqref{even-convolution} gives
\[
 \frac{\|P\|_{2k}}{\|P\|_{p_0}}
 =\frac{\|P\|_{2k}}{\|P\|_2}\frac{\|P\|_2}{\|P\|_{p_0}}
 \le\frac{\Gamma(1+km)^{1/(2k)}}{\Gamma(1+m)^{1/2}}B_m(p_0,2)
 \le C\frac{\Gamma(1+km)^{1/(2k)}}{\Gamma(1+mp_0/2)^{1/p_0}}.
\]

For the lower bound let $a_*=2/p_0$, $h=\lceil m/a_*\rceil$ and
$b=m/h$. Applying \eqref{moment-limit} with $j=km$ and
\eqref{rounded-moment} to $P_n=S_n^m$ gives
\[
 B_m(p_0,2k)\ge
 \lim_{n\to\infty}\frac{\|S_n\|_{2km}^{m}}{(h!)^{b/2}n^{m/2}}
 =\frac{((km)!)^{1/(2k)}}{(h!)^{b/2}}.
\]
By \eqref{rounded-factorial} and \eqref{uniform-stirling},
\[
 (h!)^{b/2}\le e^5 a_*^{-m/2}m^{(a_*-1)/4}\sqrt{m!}
 \asymp\Gamma(1+mp_0/2)^{1/p_0}.
\]

Applying \eqref{uniform-stirling} with $u=2k$ and $u=p_0$ gives
\[
 \frac{\Gamma(1+km)^{1/(2k)}}{\Gamma(1+mp_0/2)^{1/p_0}}
 \asymp\left(\frac{2k}{p_0}\right)^{m/2}m^{1/(4k)-1/(2p_0)}
\]
with absolute constants.

For (ii), let $P$ be a nonzero $m$-homogeneous polynomial. Since $P^\ell$ is
$\ell m$-homogeneous, \eqref{even-exact-two} gives
\[
 \begin{aligned}
 \frac{\|P\|_{2k\ell}}{\|P\|_{2\ell}}
 &=\left(\frac{\|P^\ell\|_{2k}}{\|P^\ell\|_2}\right)^{1/\ell}\\
 &\le\left(\frac{(k\ell m)!}{((\ell m)!)^k}\right)^{1/(2k\ell)}.
 \end{aligned}
\]
For the reverse inequality, take $P_n=S_n^m$ and apply
\eqref{moment-limit} with $j=k\ell m$ and $j=\ell m$. We obtain
\[
 \lim_{n\to\infty}\frac{\|P_n\|_{2k\ell}}{\|P_n\|_{2\ell}}
 =\frac{((k\ell m)!)^{1/(2k\ell)}}{((\ell m)!)^{1/(2\ell)}}.
\]
For the conjectured bound, let $M\ge1$ and $k\ge2$ be integers.
With the Stirling remainder $r$ from Lemma~\ref{lem:uniform-stirling},
\[
 \begin{aligned}
 \log\left(
 \frac{B_M(2,2k)}{k^{M/2}M^{1/(4k)-1/4}}
 \right)
 &=\frac{\log k-(k-1)\log(2\pi)}{4k}
   +\frac{r(kM)}{2k}-\frac{r(M)}2\\
 &\le-\frac{k-1}{4k}\log\pi+\frac{1}{24k^2M}<0 .
 \end{aligned}
\]
The inequalities follow from $k\le2^{k-1}$ and $0<r(x)<1/(12x)$. Taking $M=\ell m$ and
raising the resulting bound to the power $1/\ell$, we obtain
\[
 \begin{aligned}
 B_m(2\ell,2k\ell)
 &=(B_{\ell m}(2,2k))^{1/\ell}\le
 k^{m/2}(\ell m)^{1/(4k\ell)-1/(4\ell)}\\
 &\le k^{m/2}m^{1/(4k\ell)-1/(4\ell)},
 \end{aligned}
\]
because $\ell\ge1$ and the exponent of $\ell m$ is negative.
Lemma~\ref{lem:homogenization} gives the same optimal constants for
polynomials of degree at most $m$.
\end{proof}

\begingroup
\section{Dirichlet polynomials}
Under the Bohr correspondence, the degree of a monomial is the number
of prime factors of the corresponding integer, counted with multiplicity.

For a positive integer $r$, let $v_q(r)$ be the exponent of the prime $q$
in its factorization, and write
\[
 \Omega(r)=\sum_{q\ \mathrm{prime}}v_q(r),\qquad
 d_a^{\mathrm{arith}}(r)=\prod_{q\ \mathrm{prime}} b_a(v_q(r)).
\]
For a finite Dirichlet polynomial $D$ and $u>0$ put
\[
 \|D\|_{\mathcal H^u}
 =\left(\lim_{T\to\infty}\frac1{2T}
    \int_{-T}^T|D(it)|^u\,dt\right)^{1/u}.
\]
\begin{corollary}\label{dirichlet}
Let $m\ge1$ and let $D(s)=\sum_{\Omega(r)=m} A_r r^{-s}$ be a finite
Dirichlet polynomial. Then
\[
 \left(\sum_{\Omega(r)=m}
 \frac{|A_r|^2}{d_{2/p_0}^{\mathrm{arith}}(r)}\right)^{1/2}
 \le C m^{-\frac14(2/p_0-1)}\|D\|_{\mathcal H^{p_0}},
 \qquad 1\le p_0\le2,
\]
with an absolute constant $C$, and the order in $m$ is optimal uniformly
in $p_0$. The norm comparisons of Corollaries~\ref{bayart}
and~\ref{even-exponents} also hold, with the same optimal constants,
for these Dirichlet polynomials with their $\mathcal H^p$ norms.
\end{corollary}

\begin{proof}
Let $q_1,\ldots,q_n$ be the prime divisors of the integers $r$
with $A_r\ne0$, and write $\alpha_j=v_{q_j}(r)$. The Bohr correspondence
$D(s)=P(q_1^{-s},\ldots,q_n^{-s})$ gives an $m$-homogeneous polynomial $P$,
with $d_a^{\mathrm{arith}}(r)=d_a(\alpha)$. By unique factorization the numbers
$\log q_1,\ldots,\log q_n$ are rationally independent. The continuous
Kronecker--Weyl theorem applied to $|P|^u$ gives
$\|D\|_{\mathcal H^u}=\|P\|_u$ for $u>0$ (see also the Bohr lift
in \cite[Section~1]{DP} for $u\ge1$).
Conversely, every $m$-homogeneous polynomial in
finitely many variables corresponds to such a Dirichlet polynomial.
The optimal dimension-independent coefficient constant is therefore
$K_m(p_0)$, and the norm comparison constants are the corresponding
$B_m(p,q)$.
\end{proof}
\endgroup

\Needspace{4\baselineskip}
\subsection*{Funding}
CNPq research productivity fellowship 305807/2025-0 (D. M. Pellegrino).
Grayce B. Kerr Chair funds at Oklahoma State University;
DARPA Exponentiating Mathematics (ExpMath) program under Agreement
HR0011262E029 (E. V. Teixeira).

\subsection*{Declaration of AI use}
This paper builds on the homogeneous refinement of Kulikov's
inequality in \cite[Theorem~C]{NAPT}. In pursuing this line of research, we used
ChatGPT (OpenAI), within the framework of the DARPA Exponentiating
Mathematics (ExpMath) program led by E.~V.~Teixeira, to explore
alternative arguments, check calculations, assist with the formalization
and improve the exposition.
We take full responsibility for the contents of the paper.

\subsection*{Formal verification}
Theorem~\ref{main} and Corollaries~\ref{helson} and~\ref{bayart}
have been formally verified in Lean 4.19 using
mathlib. The source files and verification log are publicly available at\newline
\url{https://github.com/dmpellegrino/PeTe/tree/main/Helson-Kulikov-Bayart-Lean}.

\subsection*{Competing interests}
We have no competing interests to declare.

\subsection*{Data availability}
No datasets were generated or analyzed in this study.

\end{document}